\documentclass{article}

\usepackage{amsmath}
\usepackage{graphicx}
\usepackage[colorlinks=true, allcolors=blue]{hyperref}
\usepackage{amsfonts,amsmath,amssymb,amsthm}
\usepackage{graphicx,xcolor}
\usepackage[margin=1in]{geometry}
\usepackage{tikz}
\usetikzlibrary{calc,arrows.meta}
\usetikzlibrary{cd}
\usepackage{enumitem}
\usepackage{cleveref}

\newtheorem*{theorem*}{Theorem}
\newtheorem{theorem}{Theorem}
\newtheorem{lemma}[theorem]{Lemma}
\newtheorem{proposition}[theorem]{Proposition}
\newtheorem{corollary}[theorem]{Corollary}

\theoremstyle{definition}
\newtheorem{definition}[theorem]{Definition}
\theoremstyle{remark}
\newtheorem{remark}[theorem]{Remark}

\newtheorem{example}[theorem]{Example}

\theoremstyle{definition}
\newtheorem{problem}[theorem]{Problem}

\numberwithin{theorem}{section}

\title{Phantoms of frameworks and their stressability}
\author{Oleg Karpenkov \and Bernd Schulze}
\date{}

\begin{document}
\maketitle

\begin{abstract}
We introduce phantoms of frameworks in $\mathbb{R}^n$. A phantom is obtained
from a framework by splitting its vertices of high degree; all its vertices
have degree at most $n+1$, and it has the same space of self-stresses as the
original framework. Under natural non-degeneracy assumptions this gives a
system of equations, one for each cycle of the phantom, which describes the
self-stresses whose phantoms are non-zero on all edges. Each equation has a
combinatorial side, which is a product of auxiliary variables, and a
geometric side, which is a projectively invariant Ceva coefficient of the
cycle. As an application we give, away from explicitly described degenerate
configurations, an explicit condition for the existence of a self-stress
that is non-zero on all edges of a framework on a graph with ten vertices,
to which the previously developed method of surgeries does not apply.
\end{abstract}



\section*{Introduction}

Self-stresses of frameworks have been studied since
Maxwell~\cite{Maxwell1864}. They control the infinitesimal rigidity of
bar-and-joint frameworks and the existence of
tensegrities~\cite{WhiteWhiteley1983,RothWhiteley1981,ConnellyWhiteley1996,NixonSchulzeWhiteley2021}, and in the plane
they correspond to liftings of a framework to polyhedral
surfaces~\cite{Maxwell1864,Whiteley1982,CrapoWhiteley1993}; see
also~\cite{KMMS2023,KSS2025} for recent versions of this correspondence.
\vspace{2mm}

The existence of a non-zero self-stress is a projectively invariant property
of a framework~\cite{CrapoWhiteley1982,Izmestiev2009,NixonSchulzeWhiteley2021}, so it is
natural to look for conditions of stressability that are written in
projective terms. For graphs with a small number of vertices such geometric
conditions were found
in~\cite{GuzmanOrden2006,DKS2010,KSS2013}, and then, by the techniques of
quantisations and surgeries, in~\cite{Karpenkov2021}; see also the
survey~\cite{Karpenkov2019} and the list of open
problems~\cite{Karpenkov2018}.
\vspace{2mm}

In this paper we introduce a new technique to write a system of geometric equations describing stressability of frameworks in $\mathbb{R}^n$.
First we replace a framework $G(p)$ by its \emph{phantom}: a framework with the same space of self-stresses in which all vertices have degree at most $n+1$ (see Subsection~\ref{subsec:phantoms} and Theorem~\ref{thm:phantom-isomorphism}).
The vertices added in this construction carry auxiliary variables $x_{i,j}$.
\vspace{2mm}

Geometric conditions of stressability for frameworks whose vertices have degree at most $n+1$ were studied in~\cite{KarpenkovMueller2021}: such a framework has a non-zero self-stress if and only if a certain multiplicative $1$-form of affine ratios is exact, that is, its product along every cycle is equal to~$1$ (see also~\cite{KMPSSS2022}, where a criterion of this type is given in terms of stress monodromies).
A phantom reduces the general case to this one at the cost of the variables $x_{i,j}$.
\vspace{2mm}

Let us say precisely what is new here. The criterion for one cycle, Proposition~\ref{prop:ceva-stress}, is a version of the criterion of~\cite{KarpenkovMueller2021} written in brackets (see Remark~\ref{rem:affine-ratios}), and Lemma~\ref{lem:gluing} is the standard exactness statement. The new ingredients are the phantom (Theorem~\ref{thm:phantom-isomorphism}), the treatment of the cycles that pass through the added vertices of a phantom or turn at them (Section~\ref{sec:collinear}), and the resulting system of equations with the variables $x_{i,j}$ (Theorem~\ref{thm:system}), which we solve in two examples.
\vspace{2mm}

The equations of our system have a simple structure.
Each equation corresponds to a cycle $C$ in the phantom of $G$ and has the form
\[
  \frac{1}{X(C)}=M(C').
\]
\begin{itemize}
\item The left-hand side is a rational expression in the variables $x_{i,j}$ that depends only on the combinatorial structure of the graph $G$ and on the choice of its phantom
(Definition~\ref{def:X}).

\item The right-hand side is a projectively invariant number, the Ceva coefficient of a cycle in the realisation $G(p)$
(Definition~\ref{def:ceva-coefficient} and Corollary~\ref{cor:ceva-invariant}).
\end{itemize}
The system is described in Theorem~\ref{thm:system}, where it is written in the form $X(C)\cdot M(C')=1$.
It describes the self-stresses of $G(p)$ whose phantoms are non-zero on all edges, for frameworks in which every vertex has degree at least $n+1$ and non-hypercollinear edges, that is, every $n$ edges at a vertex are linearly independent (Remark~\ref{rem:scope}).
\vspace{2mm}

We stress that all the equations of the system are equations for cycles, and that they are projectively invariant: the right-hand side of each equation is a number that does not change under projective transformations.
\vspace{2mm}

For a generically isostatic graph, White and Whiteley~\cite{WhiteWhiteley1983} showed that
the realisations admitting a non-zero self-stress are the zeros of a single
polynomial in the brackets of the points, the \emph{pure condition} of the
graph~\cite{Penne1994}. It is obtained from a determinant, and reading a geometric statement
from it requires a Cayley factorisation~\cite{WhiteMcMillan1989,White1991,SturmfelsWhiteley1991}, which need not exist;
for a survey of special positions of frameworks from the point of view of the
Grassmann--Cayley algebra see~\cite{SidmanTraves2019}.
\vspace{2mm}

Our system is a different description of
stressability: each of its equations belongs to a cycle, and its
right-hand sides are absolute projective invariants, whereas for a bracket
polynomial only the vanishing has a projective meaning. (A ratio of two products of brackets is always an affine invariant, but in
general not a projective one: it is projectively invariant if every point
occurs the same number of times in the numerator and in the denominator, see
Proposition~\ref{prop:bracket-invariance} and
Remark~\ref{rem:bracket-not-invariant}. In particular, a pure condition
divided by a product of brackets with the same number of occurrences of
every point is also an absolute invariant, as in
Remark~\ref{rem:eight-pure}; the point is that here the invariants belong to
cycles.) The price is the auxiliary variables, which
have to be eliminated, and the restriction to self-stresses whose phantoms
are non-zero on all edges.
\vspace{2mm}

For the particular ten-vertex graph considered in
Section~\ref{sec:ten} we eliminate the variables and obtain an explicit
function $F$ of six Ceva coefficients such that, away from explicitly
described degenerate configurations, $F(p)=0$ if and only if $G(p)$ has a
self-stress that is non-zero on all edges; see Proposition~\ref{prop:ten}
and Corollary~\ref{cor:ten}. Exact computations indicate that $F$ is the
pure condition of $G$ multiplied by one additional factor and divided by a
product of brackets (Remark~\ref{rem:ten-lines}); we do not have a proof of
this identity.
\vspace{2mm}

Conditions of stressability built from ratios of brackets were also
obtained recently by Heaton~\cite{Heaton2026}, who propagates stress
coefficients along paths in an oriented line graph of $G$. His conditions
are sums over systems of paths, and they vanish as bracket polynomials;
ours are products along cycles, with auxiliary variables.
\vspace{2mm}

Let us explain why we have chosen this graph $G$ as our main example. It is
the graph considered at the end of~\cite{Karpenkov2021}: the method of
surgeries of that paper gives geometric conditions of stressability for all
generically isostatic graphs with at most nine vertices, but it does not
apply to $G$.
\vspace{2mm}

Recently Miroshnikov~\cite{Miroshnikov2026} announced that the
pure condition of $G$ is irreducible, and described the stressed
frameworks on $G$ by a system of $2730$ join-and-meet equations; according
to the accompanying formalisation in Lean~\cite{MiroshnikovLean}, no single
equation of this kind is equivalent to the pure condition (factorisations
with additional bracket factors, as in~\cite{SturmfelsWhiteley1991,Apel2016}, are not
excluded). Our condition $F=0$ is not a synthetic statement either: it is a
polynomial equation in six Ceva coefficients. But it is explicit, it is
obtained by hand from six cycles, and it is written in absolute invariants.
\vspace{2mm}

\noindent{}
{\bf Organisation of the paper.}
In Section~\ref{sec:basic} we recall the necessary definitions and introduce phantoms of frameworks and of their self-stresses.
In Section~\ref{sec:cycles} we study stresses on framed cycles in $\mathbb{R}^n$ and their Ceva coefficients.
In Section~\ref{sec:collinear} we extend this to the cycles of a phantom that pass through added vertices.
The system of equations is given in Section~\ref{sec:system}.
We apply it to a framework on eight vertices in Section~\ref{sec:eight}, and to the framework on ten vertices in Section~\ref{sec:ten}.
We conclude with an open problem in Section~\ref{sec:further}.

\section{Basic notions and definitions}\label{sec:basic}

\subsection{Frameworks and their stresses}

\begin{definition}\label{def:framework}
Let $G=(V,E)$ be a  finite graph without loops and without
multiple edges, where $V=\{v_1,\ldots,v_m\}$ denotes the set of vertices and
$E$ the set of edges. We denote by $v_iv_j$ the edge joining $v_i$ and
$v_j$.
\begin{itemize}
\item A \emph{framework} $G(p)$ in $\mathbb{R}^n$ consists of a graph
  $G=(V,E)$ and a map $p:V\to\mathbb{R}^n$ such that $p(v_i)\neq p(v_j)$ for
  every edge $v_iv_j$ of $G$. We often denote $p(v_i)$ by $p_i$. We say that
  there is an edge between $p_i$ and $p_j$ if $v_iv_j$ is an edge of $G$,
  and denote it by $p_ip_j$. Note that different vertices may be mapped to
  the same point, but the endpoints of an edge are always distinct.
\item A \emph{stress} $s$ on a framework is an assignment of real scalars
  $s_{i,j}$ to its edges $v_iv_j$, with the property $s_{i,j}=s_{j,i}$. The
  numbers $s_{i,j}$ are called \emph{stress coefficients} (also known as
  tensions and compressions, depending on the sign). 
\item  A stress $s$ is called a \emph{self-stress} if for every vertex $v_i$
  we have the equilibrium condition
  \[
    \sum_{j\,:\,v_iv_j\in E}s_{i,j}\,(p_j-p_i)=0 .
  \]
\item A pair $(G(p),s)$ is called a \emph{tensegrity} if $s$ is a
  self-stress for the framework $G(p)$.
\item A tensegrity $(G(p),s)$ (or the stress $s$) is said to be
  \emph{non-zero} if there exists an edge $v_iv_j$ of the framework with
  $s_{i,j}\neq 0$.
\end{itemize}
\end{definition}

\subsection{Phantomisations and phantoms}\label{subsec:phantoms}

Throughout the paper we assume that $n\ge 2$.
We start with the following general definition.

\begin{definition}
    Let $G$ be a graph and $v$ be one of its vertices. Denote by $N(v)$ the \emph{neighbourhood} of $v$, which is the set of all vertices of $G$ that are connected to $v$ by an edge.
\end{definition}

In the following constructive definition we introduce the notion of an
elementary phantomisation of a framework in $\mathbb{R}^n$.

\begin{definition}\label{def:elementary-phantomisation}
Consider some framework $G(p)$ in $\mathbb{R}^n$ and let $p_i$ be a vertex
of degree at least $n+2$.
\begin{itemize}
\item Let $C(p_i)=(p_{j_1},\ldots,p_{j_n})$ be an $n$-tuple of distinct
  vertices in $N(p_i)$.
\item Consider a disjoint splitting
  $N(p_i)=L(p_i)\cup R(p_i)\cup C(p_i)$ with non-empty $L(p_i)$ and
  $R(p_i)$.
\item For $k=1,\ldots,n$ let
  \[
    \hat p_{i,j_k}=(1-\lambda_k)\,p_i+\lambda_k\,p_{j_k}
    \qquad\text{for } 0<\lambda_k<1.
  \]
\end{itemize}
Then the \emph{elementary phantomisation} of $G(p)$ at $p_i$ with respect to
$(C,L,R,\lambda)$ is the framework obtained from $G(p)$ by
\begin{itemize}
\item adding the vertices $\hat p_{i,j_k}$ for $k=1,\ldots,n$;
\item duplicating the vertex $p_i$ into two copies $p_{i,R}$ and $p_{i,L}$,
  both placed at the point $p_i$;
\item removing $p_i$ and all edges emanating from it;
\item connecting $\hat p_{i,j_k}$ with $p_{i,L}$, $p_{i,R}$ and $p_{j_k}$
  for $k=1,\ldots,n$;
\item connecting $p_{i,L}$ and $p_{i,R}$ with the vertices of $L(p_i)$ and
  $R(p_i)$, respectively.
\end{itemize}
\end{definition}

\begin{figure}[t]
\centering
\begin{tikzpicture}[line width=0.75pt, every node/.style={font=\small}]
  \foreach \sh/\split in {0/0,5.6/1} {
    \begin{scope}[xshift=\sh cm]
      \draw[rotate around={52:(-1.45,1.35)}] (-1.45,1.35) ellipse (0.95 and 0.425);
      \draw[rotate around={-52:(1.45,1.35)}] (1.45,1.35) ellipse (0.95 and 0.425);
      \node[above] at (-1.55,2.12) {$L(p_i)$};
      \node[above] at (1.55,2.12) {$R(p_i)$};
      \coordinate (L1) at (-1.05,1.85); \coordinate (L2) at (-1.40,1.30); \coordinate (L3) at (-1.75,0.75);
      \coordinate (R1) at (1.05,1.85);  \coordinate (R2) at (1.40,1.30);  \coordinate (R3) at (1.75,0.75);
      \coordinate (j1) at (-1.4,-1.4);  \coordinate (j2) at (1.4,-1.4);
      \ifnum\split=0
        \coordinate (cL) at (0,0); \coordinate (cR) at (0,0);
        \draw (cL)--(j1); \draw (cR)--(j2);
      \else
        \coordinate (cL) at (-0.0707,0); \coordinate (cR) at (0.0707,0);
        \coordinate (h1) at (-0.7,-0.7); \coordinate (h2) at (0.7,-0.7);
        \draw (cL)--($(h1)+(-0.035,0.035)$); \draw (cR)--($(h1)+(0.035,-0.035)$);
        \draw (cR)--($(h2)+(0.035,0.035)$);  \draw (cL)--($(h2)+(-0.035,-0.035)$);
        \draw (h1)--(j1); \draw (h2)--(j2);
      \fi
      \foreach \k in {1,2,3} { \draw (cL)--(L\k); \draw (cR)--(R\k); }
      \foreach \t in {0.36,0.5,0.64} { \fill ($(L2)!\t!(L3)$) circle (0.7pt); \fill ($(R2)!\t!(R3)$) circle (0.7pt); }
      \foreach \v in {L1,L2,L3,R1,R2,R3,j1,j2,cL,cR} \fill (\v) circle (1.8pt);
      \node[below left] at (j1) {$p_{j_1}$}; \node[below right] at (j2) {$p_{j_2}$};
      \ifnum\split=0
        \node[below] at (0,-0.07) {$p_i$};
      \else
        \fill (h1) circle (1.8pt); \fill (h2) circle (1.8pt);
        \node[below left, inner sep=1pt] at (-0.25,0.02) {$p_{i,L}$};
        \node[below right, inner sep=1pt] at (0.25,0.02) {$p_{i,R}$};
        \node[left] at ($(h1)+(-0.07,0)$) {$\hat p_{i,j_1}$};
        \node[right] at ($(h2)+(0.07,0)$) {$\hat p_{i,j_2}$};
      \fi
    \end{scope}
  }
  \draw[-{Stealth[length=5pt]}] (2.35,0.15)--(3.25,0.15);
\end{tikzpicture}
\caption{Elementary phantomisation in the plane.}
\label{pic-1}
\end{figure}
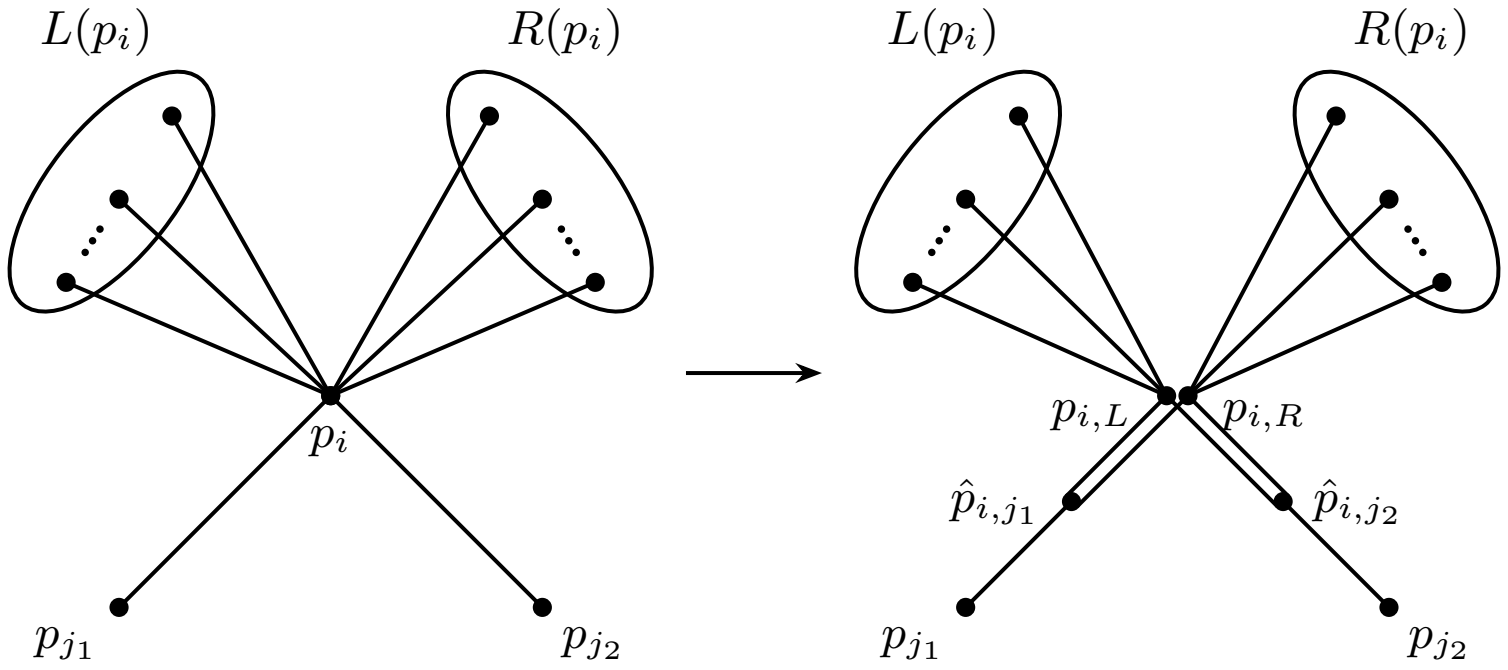

\begin{example}
In Figure~\ref{pic-1} we show an example of an elementary phantomisation in the plane.
Here $n=2$ and $C(p_i)=(p_{j_1},p_{j_2})$; the added vertices are $\hat p_{i,j_1}$ and $\hat p_{i,j_2}$, and the two copies $p_{i,L}$ and $p_{i,R}$ of $p_i$, which are placed at the same point, are drawn apart.
\end{example}

\begin{definition}
    A \emph{phantomisation} is a composition of consecutive  elementary phantomisations. We denote a phantomisation by $\Phi(G(p))$.
\end{definition}

\begin{definition}
    A  phantomisation of a framework $G(p)$ is called a \emph{phantom} of $G(p)$ if no further elementary phantomisation is possible. 
\end{definition}

\begin{remark}
   In a phantom of a framework in $\mathbb{R}^n$, all vertices have degree at
most $n+1$.
Every framework has a phantom: an elementary phantomisation at $p_i$
replaces $p_i$ by two vertices of smaller degree, and the added vertices
have degree $3\le n+1$.
\end{remark}

\begin{remark}
An elementary phantomisation should not be confused with the vertex
splitting of rigidity theory~\cite{Whiteley1990}. There a vertex is
replaced by two vertices joined by an edge, placed at different points, and
the operation is used to preserve the generic rigidity or independence of a
graph. Here the two copies of $p_i$ are not joined by an edge and are placed
at the same point, the added vertices lie on edges of the framework, and the
operation preserves the space of self-stresses of the given framework
(Theorem~\ref{thm:phantom-isomorphism}), whether it is generic or not.
\end{remark}

\begin{remark}
Phantomisations can also be defined in some $d$-dimensional plane $\pi$, if it is known that all the edges incident to $p_i$ are contained in $\pi$. In this case $C(p_i)$ should contain $d$ elements. We do not use this version in the present paper.
\end{remark}

\subsection{Stressability at added vertices}

It turns out that stresses of the original framework can be lifted to its phantomisations in the following natural way.

\begin{definition}\label{def:phantomstress}
Let $s$ be a self-stress of $G(p)$, and let $\Phi(G(p))$ be the elementary
phantomisation of $G(p)$ at $p_i$ with respect to $(C,L,R,\lambda)$. Assume
that the vectors $p_{j_k}-p_i$, $k=1,\ldots,n$, are linearly independent.
Then there are unique real numbers $a_1,\ldots,a_n$ such that
\begin{equation}\label{eq:split}
  \sum_{p_l\in L(p_i)}s_{i,l}\,(p_l-p_i)
  +\sum_{k=1}^{n}a_k\,(p_{j_k}-p_i)=0 .
\end{equation}
The \emph{elementary phantomisation} $\Phi(s)$ of the self-stress $s$ is the
following stress on $\Phi(G(p))$:
\begin{itemize}
\item on the edge $\hat p_{i,j_k}\,p_{j_k}$:
  $\dfrac{1}{1-\lambda_k}\,s_{i,j_k}$, for $k=1,\ldots,n$;
\item on the edge $\hat p_{i,j_k}\,p_{i,L}$:
  $\dfrac{1}{\lambda_k}\,a_k$, for $k=1,\ldots,n$;
\item on the edge $\hat p_{i,j_k}\,p_{i,R}$:
  $\dfrac{1}{\lambda_k}\,(s_{i,j_k}-a_k)$, for $k=1,\ldots,n$;
\item on the edges $p_{i,L}\,p_l$ with $p_l\in L(p_i)$ and $p_{i,R}\,p_l$
  with $p_l\in R(p_i)$: the stress $s_{i,l}$;
\item on all other edges: the stress of $(G(p),s)$.
\end{itemize}
If $s_{i,j_k}\neq 0$, we write $a_k=x_k\,s_{i,j_k}$. Then the stresses on
the edges $\hat p_{i,j_k}\,p_{i,L}$ and $\hat p_{i,j_k}\,p_{i,R}$ are
\[
  \frac{1}{\lambda_k}\,x_k\,s_{i,j_k}
  \qquad\text{and}\qquad
  \frac{1}{\lambda_k}\,(1-x_k)\,s_{i,j_k}.
\]
\end{definition}

Elementary phantomisations of self-stresses allow us to define general phantoms of self-stresses.

\begin{lemma}\label{lem:phantom-self-stress}
The elementary phantomisation $\Phi(s)$ of a self-stress $s$ is a
self-stress of $\Phi(G(p))$.
\end{lemma}

\begin{proof}
Since $\hat p_{i,j_k}-p_i=\lambda_k\,(p_{j_k}-p_i)$ and
$p_{j_k}-\hat p_{i,j_k}=(1-\lambda_k)\,(p_{j_k}-p_i)$, the forces of
$\Phi(s)$ in the three edges at $\hat p_{i,j_k}$ are
$s_{i,j_k}(p_{j_k}-p_i)$, $-a_k(p_{j_k}-p_i)$ and
$-(s_{i,j_k}-a_k)(p_{j_k}-p_i)$, with sum zero. The force at $p_{j_k}$ in
the edge to $\hat p_{i,j_k}$ equals the force of $s$ in the edge
$p_{j_k}p_i$, so the equilibrium at $p_{j_k}$ is preserved. The sum of the
forces at $p_{i,L}$ is the left-hand side of~\eqref{eq:split}, which is
zero. The sum of the forces at $p_{i,L}$ and at $p_{i,R}$ together is the
sum of the forces of $s$ at $p_i$, which is zero; hence the forces at
$p_{i,R}$ also sum to zero. At all other vertices nothing has changed.
\end{proof}

\begin{definition}
Let $s$ be a self-stress of $G(p)$ and let $\Phi(G(p))$ be its phantomisation obtained by several elementary phantomisations, such that the assumption of linear independence in Definition~\ref{def:phantomstress} holds at each step.
Then by Lemma~\ref{lem:phantom-self-stress}
we have a self-stress obtained by applying elementary phantomisations to $s$. We call this self-stress the {\it phantom of a self-stress} $s$ for $\Phi(G(p))$. Denote it by $\Phi(s)$.
\end{definition}

\begin{definition}
We say that a vertex in a framework in $\mathbb R^n$ has {\it non-hypercollinear} edges if 
every $n$-tuple of these edges is linearly independent.
\end{definition}

\begin{theorem}\label{thm:phantom-isomorphism}
Let $G(p)$ be a framework in $\mathbb{R}^n$ such that every vertex of degree
at least $n+2$ has non-hypercollinear edges. Then $s\mapsto\Phi(s)$ is an
isomorphism between the space of self-stresses of $G(p)$ and the space of
self-stresses of $\Phi(G(p))$.
\end{theorem}
\begin{proof}
A phantomisation is a composition of elementary phantomisations. So it is
sufficient to consider an elementary phantomisation $\Phi$ of $G(p)$ at
$p_i$ with respect to $(C,L,R,\lambda)$, and to check that $\Phi(G(p))$
satisfies the assumption of the theorem again.

\medskip\noindent\emph{The map is well defined and linear.}
The vertex $p_i$ has degree at least $n+2$, so it has non-hypercollinear
edges, and the vectors $p_{j_k}-p_i$, $k=1,\ldots,n$, are linearly
independent. Hence $\Phi(s)$ is defined for every self-stress $s$ of
$G(p)$, and it is a self-stress of $\Phi(G(p))$ by
Lemma~\ref{lem:phantom-self-stress}. The numbers $a_k$
in~\eqref{eq:split} depend linearly on $s$, so the map $s\mapsto\Phi(s)$
is linear.

\medskip\noindent\emph{Injectivity.}
The self-stress $s$ is recovered from $\Phi(s)$: on the edge $p_ip_{j_k}$
it is equal to $(1-\lambda_k)$ times the stress of $\Phi(s)$ on
$\hat p_{i,j_k}\,p_{j_k}$, and on all other edges the stresses of $s$ and
of $\Phi(s)$ coincide.

\medskip\noindent\emph{Surjectivity.}
Let $\sigma$ be a self-stress of $\Phi(G(p))$. Denote by $\alpha_k$,
$\beta_k$ and $\gamma_k$ its stresses on the edges
$\hat p_{i,j_k}\,p_{i,L}$, $\hat p_{i,j_k}\,p_{i,R}$ and
$\hat p_{i,j_k}\,p_{j_k}$. We define a stress $s$ on $G(p)$ as follows:
$s_{i,j_k}=(1-\lambda_k)\gamma_k$ for $k=1,\ldots,n$; the stress $s_{i,l}$
is the stress of $\sigma$ on $p_{i,L}\,p_l$ if $p_l\in L(p_i)$, and on
$p_{i,R}\,p_l$ if $p_l\in R(p_i)$; on all other edges $s$ coincides with
$\sigma$. Since $\hat p_{i,j_k}-p_i=\lambda_k\,(p_{j_k}-p_i)$ and
$p_{j_k}-\hat p_{i,j_k}=(1-\lambda_k)\,(p_{j_k}-p_i)$, the equilibrium
conditions of $\sigma$ at $\hat p_{i,j_k}$, at $p_{i,L}$ and at $p_{i,R}$
read
\begin{gather*}
  (1-\lambda_k)\,\gamma_k=\lambda_k\,(\alpha_k+\beta_k),\\
  \sum_{p_l\in L(p_i)}s_{i,l}\,(p_l-p_i)
    +\sum_{k=1}^{n}\lambda_k\alpha_k\,(p_{j_k}-p_i)=0,\qquad
  \sum_{p_l\in R(p_i)}s_{i,l}\,(p_l-p_i)
    +\sum_{k=1}^{n}\lambda_k\beta_k\,(p_{j_k}-p_i)=0 .
\end{gather*}
Adding the last two equations and using the first one, we get the
equilibrium condition of $s$ at $p_i$. The force of $s$ at $p_{j_k}$ in the
edge to $p_i$ equals the force of $\sigma$ at $p_{j_k}$ in the edge to
$\hat p_{i,j_k}$, and at all other vertices nothing has changed. So $s$ is a
self-stress of $G(p)$. The second equation shows that the numbers
of~\eqref{eq:split} for $s$ are $a_k=\lambda_k\alpha_k$, since these
numbers are unique. Therefore the stresses of $\Phi(s)$ on the three edges
at $\hat p_{i,j_k}$ are
\[
  \frac{a_k}{\lambda_k}=\alpha_k,\qquad
  \frac{s_{i,j_k}-a_k}{\lambda_k}=\beta_k,\qquad
  \frac{s_{i,j_k}}{1-\lambda_k}=\gamma_k,
\]
that is, $\Phi(s)=\sigma$.

\medskip\noindent\emph{The assumption is inherited.}
The edges at $p_{i,L}$ and at $p_{i,R}$ have the directions of pairwise
different edges of $G(p)$ at $p_i$ (the edge to $\hat p_{i,j_k}$ has the
direction of the edge $p_ip_{j_k}$). So these two vertices have
non-hypercollinear edges. At every other vertex of $G(p)$ the directions of
the edges do not change, and the added vertices have degree $3<n+2$. Hence
every vertex of $\Phi(G(p))$ of degree at least $n+2$ has
non-hypercollinear edges.
\end{proof}

\section{Equilibrium conditions for cycles in $\mathbb R^n$}\label{sec:cycles}

\begin{definition}\label{def:bracket}
  For $n+1$ points $p_1,\ldots,p_{n+1}\in\mathbb{R}^n$ we define the \emph{bracket}
  $$
  [p_1 \ldots p_{n+1}]=\det(p_1{-}p_{n+1},\ldots,p_n{-}p_{n+1}).
  $$
\end{definition}

\begin{remark}\label{rem:bracket}
Writing $\tilde p=(p,1)\in\mathbb{R}^{n+1}$ for $p\in\mathbb{R}^n$, we have
\[
  [p_1\ldots p_{n+1}]=\det(\tilde p_1,\ldots,\tilde p_{n+1}),
\]
as one sees by subtracting the last column from all the others. In
particular, the bracket changes its sign when two of its arguments are
interchanged, and it vanishes if and only if the points
$p_1,\ldots,p_{n+1}$ lie in a common hyperplane.
\end{remark}


\begin{definition}\label{def:framed-cycle}
A \emph{framed cycle} $C(p,q)$ in $\mathbb{R}^n$ consists of
\begin{itemize}
\item a cycle with vertices $p_1,\ldots,p_N$, where $N\ge 3$, and edges
  $p_ip_{i+1}$, with indices taken modulo $N$;
\item for every vertex $p_i$ of the cycle, $n-1$ \emph{frame edges}
  $p_iq_{i,k}$, $k=1,\ldots,n-1$, joining $p_i$ to \emph{frame points}
  $q_{i,1},\ldots,q_{i,n-1}$.
\end{itemize}
Frame points at different vertices may coincide, and a frame point may be a
vertex of the cycle. We write $q_i$ for the tuple
$(q_{i,1},\ldots,q_{i,n-1})$ and, for points $a,b\in\mathbb{R}^n$,
\[
  [\,a\,b\,q_i\,]=[\,a\,b\,q_{i,1}\ldots q_{i,n-1}\,].
\]
A framed cycle \emph{in a framework} $G(p)$ is a framed cycle all of whose
edges are edges of $G(p)$.
\end{definition}

\begin{definition}\label{def:ceva-coefficient}
Let $C(p,q)$ be a framed cycle in $\mathbb{R}^n$ such that the brackets
$[\,p_i\,p_{i+1}\,q_i\,]$ and $[\,p_i\,p_{i+1}\,q_{i+1}\,]$ are non-zero for
all $i$. The \emph{Ceva (monodromy) coefficient} of the oriented framed
cycle $C(p,q)$ is
\[
  M\bigl(C(p,q)\bigr)
  =\prod_{i=1}^{N}
   \frac{[\,p_i\,p_{i+1}\,q_{i+1}\,]}{[\,p_i\,p_{i+1}\,q_i\,]},
\]
where the indices are taken modulo $N$. If the orientation of the cycle is
reversed, every factor is replaced by its inverse, so
$M\bigl(C(p,q)\bigr)$ is replaced by $1/M\bigl(C(p,q)\bigr)$.
\end{definition}

\begin{definition}\label{def:stress-framed-cycle}
A \emph{stress} on a framed cycle $C(p,q)$ in $\mathbb{R}^n$ is an
assignment of real numbers $s_{i,i+1}$ to the edges $p_ip_{i+1}$ and
$t_{i,k}$ to the frame edges $p_iq_{i,k}$ (indices $i$ modulo $N$) such that
at every vertex $p_i$ of the cycle
\begin{equation}\label{eq:equilibrium}
  s_{i-1,i}\,(p_{i-1}-p_i)+s_{i,i+1}\,(p_{i+1}-p_i)
  +\sum_{k=1}^{n-1}t_{i,k}\,(q_{i,k}-p_i)=0 .
\end{equation}
No condition is imposed at the frame points. A stress is \emph{non-zero} if
at least one of the numbers $s_{i,i+1}$, $t_{i,k}$ is non-zero.
\end{definition}

\begin{proposition}\label{prop:ceva-stress}
Let $C(p,q)$ be a framed cycle in $\mathbb{R}^n$ such that the brackets
$[\,p_i\,p_{i+1}\,q_i\,]$ and $[\,p_i\,p_{i+1}\,q_{i+1}\,]$ are non-zero for
all $i$.
\begin{enumerate}
\item[(i)] Real numbers $s_{i,i+1}$, $i=1,\ldots,N$, can be completed by
  numbers $t_{i,k}$ to a stress on $C(p,q)$ if and only if
  \begin{equation}\label{eq:local-relation}
    s_{i,i+1}\,[\,p_i\,p_{i+1}\,q_i\,]=s_{i-1,i}\,[\,p_{i-1}\,p_i\,q_i\,]
    \qquad\text{for all } i .
  \end{equation}
  In this case the numbers $t_{i,k}$ are unique, and for all integers
  $a\le b$ we have, with indices taken modulo $N$,
  \begin{equation}\label{eq:propagation}
    s_{b,b+1}\,[\,p_b\,p_{b+1}\,q_b\,]
    =s_{a,a+1}\,[\,p_a\,p_{a+1}\,q_a\,]\,
     \prod_{i=a}^{b-1}
     \frac{[\,p_i\,p_{i+1}\,q_{i+1}\,]}{[\,p_i\,p_{i+1}\,q_i\,]} .
  \end{equation}
\item[(ii)] A non-zero stress on $C(p,q)$ exists if and only if
  $M\bigl(C(p,q)\bigr)=1$. In this case it is unique up to a scalar factor,
  and $s_{i,i+1}\neq 0$ for all $i$.
\end{enumerate}
\end{proposition}
\begin{proof}
(i) Fix $i$ and real numbers $s_{i-1,i}$, $s_{i,i+1}$, and set
$w=s_{i-1,i}(p_{i-1}-p_i)+s_{i,i+1}(p_{i+1}-p_i)$ and $u_k=q_{i,k}-p_i$ for
$k=1,\ldots,n-1$. The vectors $u_1,\ldots,u_{n-1}$ are linearly independent,
since $[\,p_i\,p_{i+1}\,q_i\,]\neq 0$. Thus there exist numbers $t_{i,k}$
with $w+\sum_{k}t_{i,k}u_k=0$ if and only if
$\det(w,u_1,\ldots,u_{n-1})=0$, and the numbers $t_{i,k}$ are then unique.
By linearity of the determinant in the first argument we have
\[
  \det(w,u_1,\ldots,u_{n-1})
  =s_{i-1,i}\,[\,p_{i-1}\,q_i\,p_i\,]+s_{i,i+1}\,[\,p_{i+1}\,q_i\,p_i\,],
\]
where the points in the brackets are taken in the indicated order. The
bracket changes its sign when two of its arguments are interchanged
(Remark~\ref{rem:bracket}). Moving $p_i$ to the second position in the
first bracket takes $n-1$ transpositions, and moving it to the first
position in the second bracket takes $n$ transpositions. Hence
\[
  \det(w,u_1,\ldots,u_{n-1})
  =(-1)^n\bigl(s_{i,i+1}\,[\,p_i\,p_{i+1}\,q_i\,]
               -s_{i-1,i}\,[\,p_{i-1}\,p_i\,q_i\,]\bigr).
\]
So~\eqref{eq:equilibrium} can be solved for the numbers $t_{i,k}$ if and
only if the relation in~\eqref{eq:local-relation} holds for this $i$, and
the solution is unique. As each $t_{i,k}$ occurs only in the equilibrium
condition at $p_i$, this proves the equivalence in (i) and the uniqueness
of the numbers $t_{i,k}$. It remains to prove~\eqref{eq:propagation}. Set
$\sigma_i=s_{i,i+1}\,[\,p_i\,p_{i+1}\,q_i\,]$.
Then~\eqref{eq:local-relation} becomes
\[
  \sigma_i=\sigma_{i-1}\,
  \frac{[\,p_{i-1}\,p_i\,q_i\,]}{[\,p_{i-1}\,p_i\,q_{i-1}\,]},
\]
where the fraction is the factor of $M\bigl(C(p,q)\bigr)$ with index $i-1$.
Applying this relation successively for $i=a+1,\ldots,b$ we
obtain~\eqref{eq:propagation}.

\medskip

(ii) For $a=1$ and $b=N+1$ the product in~\eqref{eq:propagation} is
$M\bigl(C(p,q)\bigr)$, so every stress satisfies
$\sigma_{N+1}=M\bigl(C(p,q)\bigr)\,\sigma_1$, where $\sigma_{N+1}=\sigma_1$
because the indices are taken modulo $N$. If $\sigma_1=0$, then all
$\sigma_b$ vanish by~\eqref{eq:propagation}, so all $s_{b,b+1}$ vanish, and
then all $t_{i,k}$ vanish by~\eqref{eq:equilibrium}, because the vectors
$q_{i,k}-p_i$, $k=1,\ldots,n-1$, are linearly independent. So a non-zero
stress has $\sigma_1\neq 0$, which implies $M\bigl(C(p,q)\bigr)=1$.
Moreover, by~\eqref{eq:propagation} all $s_{b,b+1}$ are non-zero and
determined by $s_{1,2}$, and by (i) they determine all $t_{i,k}$; hence the
stress is unique up to a scalar factor.
\vspace{2mm}

Conversely, let $M\bigl(C(p,q)\bigr)=1$. Set $\sigma_1=1$ and define
$\sigma_b$ for $b=2,\ldots,N+1$ by~\eqref{eq:propagation} with $a=1$. Then
$\sigma_{N+1}=M\bigl(C(p,q)\bigr)=1=\sigma_1$, so the numbers
$s_{b,b+1}=\sigma_b/[\,p_b\,p_{b+1}\,q_b\,]$ are well defined modulo $N$ and
satisfy~\eqref{eq:local-relation} for all $i$. By (i) they can be completed
to a stress on $C(p,q)$, which is non-zero.
\end{proof}

We now show that the Ceva coefficient is projectively invariant. This is a consequence of the following proposition.

\begin{proposition}\label{prop:bracket-invariance}
Consider finitely many points of $\mathbb{RP}^n$, and fix a homogeneous representative
$\tilde p\in\mathbb{R}^{n+1}\setminus\{0\}$ for each point $p$.
Set $[p_1\ldots p_{n+1}]=\det(\tilde p_1,\ldots,\tilde p_{n+1})$. Let $F$ be a
ratio of two products of such brackets, all of them non-zero, and suppose
that every point occurs the same number of times in the numerator as in the
denominator. Then:
\begin{enumerate}
\item[(i)] the value of $F$ does not depend on the choice of the homogeneous
  representatives, so $F$ is a well-defined function of the points of
  $\mathbb{RP}^n$;
\item[(ii)] $F$ is invariant under projective transformations: if $\phi$ is
  a projective transformation of $\mathbb{RP}^n$, then replacing every point
  $p$ by $\phi(p)$ does not change the value of $F$.
\end{enumerate}
\end{proposition}

\begin{proof}
(i) Replacing a representative $\tilde p$ by $t\tilde p$ with $t\neq 0$
multiplies every bracket containing $p$ by $t$. Since $p$ occurs equally
often in the numerator and in the denominator, the factors cancel.
\vspace{2mm}

(ii) Let $A\in GL_{n+1}(\mathbb{R})$ represent $\phi$. Then $A\tilde p$ is a
representative of $\phi(p)$, and by part~(i) we may use these
representatives to evaluate $F$ at the image points. We have
$\det(A\tilde p_1,\ldots,A\tilde p_{n+1})
 =\det A\cdot\det(\tilde p_1,\ldots,\tilde p_{n+1})$.
Every bracket contains $n+1$ points, so by assumption the numerator and the
denominator of $F$ contain the same number of brackets, and the powers of
$\det A$ cancel.
\end{proof}

\begin{corollary}\label{cor:ceva-invariant}
The Ceva coefficient $M\bigl(C(p,q)\bigr)$ of a framed cycle in
$\mathbb{R}^n$ is projectively invariant: it does not change under a
projective transformation that sends all vertices and all frame points of
the cycle to points of $\mathbb{R}^n$.
\end{corollary}

\begin{proof}
By Remark~\ref{rem:bracket}, the bracket of Definition~\ref{def:bracket} is
the bracket of Proposition~\ref{prop:bracket-invariance} for the representatives $\tilde p=(p,1)$. All brackets in the definition of $M$ are
non-zero by assumption. We check the remaining assumption of
Proposition~\ref{prop:bracket-invariance} for
\[
  M\bigl(C(p,q)\bigr)
  =\prod_{i=1}^{N}\frac{[\,p_i\,p_{i+1}\,q_{i+1}\,]}{[\,p_i\,p_{i+1}\,q_i\,]},
\]
where the indices are taken modulo $N$. In the $i$-th factor, the numerator
and the denominator both contain $p_i$ and $p_{i+1}$, so every symbol $p_j$
occurs equally often in the numerator and in the denominator of $M$. Every
symbol $q_{j,k}$ occurs exactly once in the numerators, in the factor with
$i=j-1$, and exactly once in the denominators, in the factor with $i=j$.
Hence every symbol occurs equally often in the numerator and in the
denominator. If several symbols denote the same point (for instance, if
several frame points coincide, or if a frame point is itself a vertex of
the cycle), the numbers of occurrences add up, so the same holds for every
point.
\end{proof}

\begin{remark}\label{rem:bracket-not-invariant}
The value of a single bracket is not projectively invariant. Let $\phi$ be
a projective transformation represented by a matrix
$A\in GL_{n+1}(\mathbb{R})$, and for $p\in\mathbb{R}^n$ let $w(p)$ be the
last coordinate of the vector $A\tilde p$, where $\tilde p=(p,1)$. If
$w(p_i)\neq 0$ for $i=1,\ldots,n+1$, then
\[
  [\,\phi(p_1)\ldots\phi(p_{n+1})\,]
  =\frac{\det A}{w(p_1)\cdots w(p_{n+1})}\,[\,p_1\ldots p_{n+1}\,],
\]
since $A\tilde p_i=w(p_i)\,(\phi(p_i),1)$. In particular, already an affine
transformation multiplies every bracket by the determinant of its linear
part. So a polynomial in brackets that is homogeneous in every point is a
\emph{relative} invariant: its value changes under projective
transformations, and only its vanishing has a projective meaning. This is
the case for the pure condition of~\cite{WhiteWhiteley1983}. In the Ceva coefficient all
these factors cancel, so $M\bigl(C(p,q)\bigr)$ is an \emph{absolute}
invariant: it is the same number for projectively equivalent framed cycles.
This is the reason why we write all our conditions in terms of Ceva
coefficients of cycles.
\end{remark}

\begin{remark}\label{rem:affine-ratios}
The Ceva coefficient can be written as a product of affine ratios. For a
vertex $p_i$ of a framed cycle in $\mathbb{R}^n$, let $H_i$ be the
hyperplane through $p_i$ and the frame points $q_{i,1},\ldots,q_{i,n-1}$,
and assume that $p_{i-1}\neq p_{i+1}$ and that the line $p_{i-1}p_{i+1}$ meets
$H_i$ in a point $r_i$.
Then
\[
  \frac{[\,p_{i-1}\,p_i\,q_i\,]}{[\,p_i\,p_{i+1}\,q_i\,]}
  =\frac{r_i-p_{i-1}}{p_{i+1}-r_i},
\]
where the ratio of two parallel vectors denotes their coefficient of
proportionality. Consequently,
\[
  M\bigl(C(p,q)\bigr)=\prod_{i=1}^{N}\frac{r_i-p_{i-1}}{p_{i+1}-r_i}.
\]
For a triangle in the plane, $r_i$ is the point in which the frame edge at
$p_i$ meets the opposite side, and $M\bigl(C(p,q)\bigr)=1$ is the condition
of Ceva's theorem (see, e.g.,~\cite{RichterGebert2011}); in this form the criterion appears in~\cite{KarpenkovMueller2021}. A single factor of this product is an affine ratio and is not projectively
invariant; only the full product is.
\end{remark}

\begin{problem} Can the Ceva coefficient be written as a product of cross-ratios in a
  natural way?
\end{problem}

\section{Cycles through added vertices}\label{sec:collinear}

In a phantom, every added vertex $\hat p_{i,j_k}$ has degree $3$, and its
three edges lie on one line. A cycle passing through such a vertex is not a
framed cycle in the sense of Definition~\ref{def:framed-cycle}, and its
Ceva coefficient is not defined. In this section we extend the results of
the previous section to such cycles.

\begin{definition}\label{def:collinear-vertex}
A \emph{framed cycle with collinear vertices} $C(p,q)$ in $\mathbb{R}^n$
consists of a cycle with vertices $p_1,\ldots,p_N$ and edges $p_ip_{i+1}$
(indices modulo $N$), in which every vertex $p_m$ is of one of the following
two types.
\begin{itemize}
\item \emph{Regular:} there are $n-1$ frame edges $p_mq_{m,k}$,
  $k=1,\ldots,n-1$, and the brackets $[\,p_{m-1}\,p_m\,q_m\,]$ and
  $[\,p_m\,p_{m+1}\,q_m\,]$ are non-zero.
\item \emph{Collinear:} there is one frame edge $p_mq_m$, the points
  $p_{m-1}$, $p_m$, $p_{m+1}$, $q_m$ lie on one line, and $p_m$ is different
  from the other three.
\end{itemize}
A \emph{stress} on $C(p,q)$ is an assignment of real numbers to its edges
and frame edges such that the equilibrium condition holds at every vertex
$p_m$ of the cycle; at a collinear vertex it reads
\begin{equation}\label{eq:equilibrium-collinear}
  s_{m-1,m}\,(p_{m-1}-p_m)+s_{m,m+1}\,(p_{m+1}-p_m)+t_m\,(q_m-p_m)=0 .
\end{equation}
The \emph{reduced framed cycle} $C'(p',q')$ is obtained from $C(p,q)$ by
deleting all collinear vertices together with their frame edges, and
joining regular vertices that become consecutive by an edge. We always
assume that $C'(p',q')$ has at least three vertices and that the endpoints
of each of its edges are distinct points.
\end{definition}

\begin{definition}\label{def:transmission}
Let $p_m$ be a collinear vertex of a framed cycle with collinear vertices
$C(p,q)$, and consider a stress on $C(p,q)$ with $s_{m-1,m}\neq 0$. The
\emph{transmission ratio} of the stress at $p_m$ is the number $x_m$ defined
by
\[
  s_{m,m+1}\,(p_{m+1}-p_m)=-x_m\,s_{m-1,m}\,(p_{m-1}-p_m).
\]
\end{definition}

\begin{figure}[ht]
\centering
\begin{tikzpicture}[scale=1.1, line width=0.75pt, every node/.style={font=\small}]
  \coordinate (A)  at (0,0);        \coordinate (M1) at (3,0);
  \coordinate (M2) at (6,0);        \coordinate (B)  at (9,0);
  \def\qd{0.21}
  \coordinate (Q1) at (4.2,-\qd);   \coordinate (Q2) at (7.2,-\qd);
  \draw (A) -- (-0.75,1.3) node[above] {$q'_j$};
  \draw (B) -- (9.75,1.3)  node[above] {$q'_{j+1}$};
  \draw (M1) arc[start angle=180, end angle=270, radius=\qd] -- (Q1);
  \draw (M2) arc[start angle=180, end angle=270, radius=\qd] -- (Q2);
  \draw[line width=1.7pt, line join=round] (-0.95,-1.15) -- (A) -- (B) -- (9.95,-1.15);
  \foreach \p in {A,B,Q1,Q2} \fill (\p) circle (1.8pt);
  \foreach \p in {M1,M2} \draw[fill=white, line width=0.6pt] (\p) circle (1.8pt);
  \node[below right, inner sep=2.5pt] at (A) {$p'_j$};
  \node[below left, inner sep=2.5pt]  at (B) {$p'_{j+1}$};
  \node[below left, inner sep=2pt]    at (M1) {$p_m$};
  \node[below left, inner sep=2pt]    at (M2) {$p_{m+1}$};
  \node[below right, inner sep=2pt] at (Q1) {$q_m$};
  \node[below right, inner sep=2pt] at (Q2) {$q_{m+1}$};
  \node[above] at (1.5,0.06) {$\gamma_{m-1}$};
  \node[above] at (4.5,0.06) {$x_m\gamma_{m-1}$};
  \node[above] at (7.5,0.06) {$x_{m+1}x_m\gamma_{m-1}$};
\end{tikzpicture}
\caption{An edge $p'_jp'_{j+1}$ of the reduced cycle.}
\label{fig:collinear}
\end{figure}
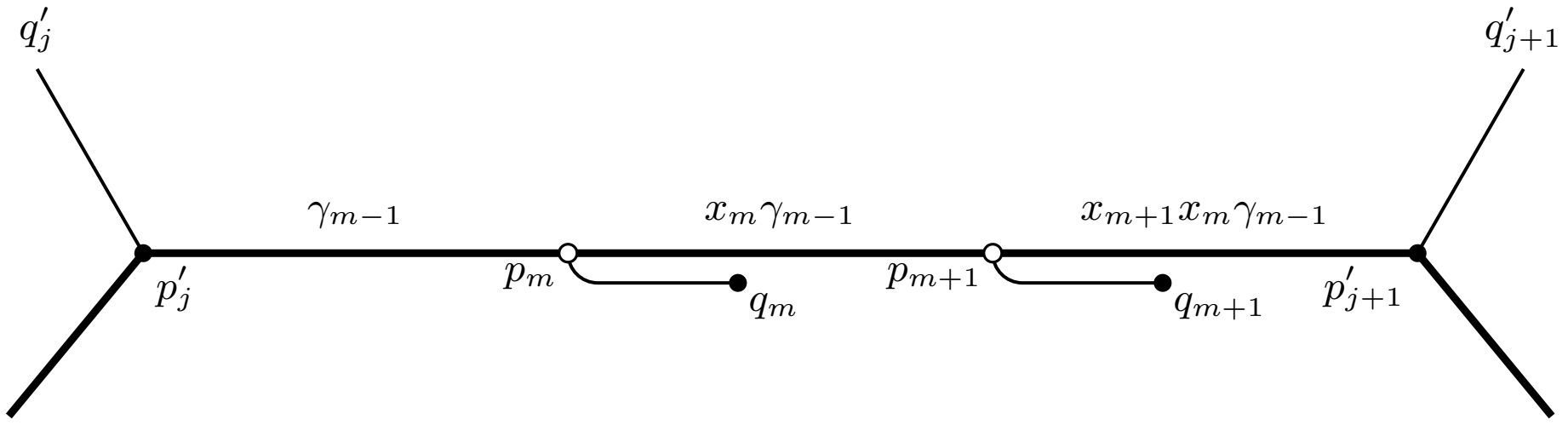

\begin{remark}\label{rem:transmission}
The vectors $s_{m-1,m}(p_{m-1}-p_m)$, $s_{m,m+1}(p_{m+1}-p_m)$ and
$t_m(q_m-p_m)$ are the forces acting on $p_m$ along its three edges. At a
collinear vertex they lie on one line, so the equilibrium
condition~\eqref{eq:equilibrium-collinear} is a single linear equation and
does not determine the ratio of $s_{m,m+1}$ and $s_{m-1,m}$. The
transmission ratio is the remaining free parameter: the force in the edge
$p_mp_{m+1}$ balances the proportion $x_m$ of the force in the edge
$p_{m-1}p_m$, and the force in the frame edge balances the proportion
$1-x_m$.
\vspace{2mm}

Let $p'_j$ and $p'_{j+1}$ be consecutive vertices of the reduced cycle.
Every vertex between them is collinear, so all the edges from $p'_j$ to
$p'_{j+1}$ lie on the line through these two points, and the force in each
of them is a multiple
\[
  s_{m,m+1}\,(p_{m+1}-p_m)=\gamma_m\,(p'_{j+1}-p'_j)
\]
of one and the same vector. We call $\gamma_m$ the force in the edge
$p_mp_{m+1}$, measured along the edge $p'_jp'_{j+1}$ of the reduced cycle.
In these terms Definition~\ref{def:transmission} reads
$\gamma_m=x_m\gamma_{m-1}$: passing a collinear vertex multiplies the force
by the transmission ratio. This is shown in Figure~\ref{fig:collinear},
which is drawn for $n=2$. There the collinear vertices are white. The frame
points $q_m$ and $q_{m+1}$ lie on the line of the cycle; they are drawn off
it, and their edges bent, to make them visible.
\end{remark}

\begin{proposition}\label{prop:collinear}
Let $C(p,q)$ be a framed cycle with collinear vertices in $\mathbb{R}^n$,
and for every collinear vertex $p_m$ let a real number $x_m\neq 0$ be given.
Then there exists a stress on $C(p,q)$ with $s_{i,i+1}\neq 0$ for all $i$
and with transmission ratio $x_m$ at every collinear vertex $p_m$ if and
only if
\[  M\bigl(C'(p',q')\bigr)\cdot\prod_{m}x_m=1,
\]
where $C'(p',q')$ is the reduced framed cycle and the product is taken over
all collinear vertices of $C(p,q)$. In this case the stress is unique up to
a scalar factor.
\end{proposition}
\begin{proof}
The idea is to measure the force in each edge of the cycle along the
corresponding edge of the reduced cycle. In these terms, passing a collinear
vertex $p_m$ multiplies the force by $x_m$, and passing a regular vertex is
governed by the local relation~\eqref{eq:local-relation} for the reduced
cycle. Going once around the cycle then gives the product of all $x_m$ and
of all factors of $M\bigl(C'(p',q')\bigr)$.
\vspace{2mm}

Let $p'_1,\ldots,p'_r$ be the regular vertices of $C(p,q)$ in their cyclic
order, so that $p'_j=p_{a_j}$ with $a_1<a_2<\cdots<a_r<a_1+N$, and set
$a_{r+1}=a_1+N$. These are the vertices of the reduced framed cycle
$C'(p',q')$, and the indices of $p'_j$ are taken modulo $r$.

\medskip\noindent\emph{Step 1: the reduced cycle.}
Fix $j$. The vertices $p_m$ with $a_j<m<a_{j+1}$ are collinear. A collinear
vertex lies on one line with its two neighbours and is different from both
of them. Therefore all points $p_m$ with $a_j\le m\le a_{j+1}$ lie on one
line, and consecutive ones are distinct. Since $p'_j\neq p'_{j+1}$ by
assumption, this is the line through $p'_j$ and $p'_{j+1}$. Hence for
$a_j\le m<a_{j+1}$ there are real numbers $c_m\neq 0$ with
\[
  p_{m+1}-p_m=c_m\,(p'_{j+1}-p'_j).
\]
A bracket is an affine function of each of its arguments, and it vanishes
when two arguments coincide. Therefore
\[
  [\,p_{a_j-1}\,p'_j\,q'_j\,]=c_{a_j-1}\,[\,p'_{j-1}\,p'_j\,q'_j\,],
  \qquad
  [\,p'_j\,p_{a_j+1}\,q'_j\,]=c_{a_j}\,[\,p'_j\,p'_{j+1}\,q'_j\,].
\]
The left-hand sides are non-zero because $p'_j$ is a regular vertex of
$C(p,q)$. So all brackets in the definition of $M\bigl(C'(p',q')\bigr)$ are
non-zero, and the Ceva coefficient of the reduced cycle is defined.
\vspace{2mm}

Now let numbers $s_{m,m+1}$ be given on the edges of the cycle. We set
$\gamma_m=c_m\,s_{m,m+1}$, so that
\begin{equation}\label{eq:gamma}
  s_{m,m+1}\,(p_{m+1}-p_m)=\gamma_m\,(p'_{j+1}-p'_j)
  \qquad\text{for } a_j\le m<a_{j+1}.
\end{equation}
Thus $\gamma_m$ is the force in the edge $p_mp_{m+1}$, measured along the
edge $p'_jp'_{j+1}$ of the reduced cycle. Since $c_m\neq 0$, the numbers
$s_{m,m+1}$ and $\gamma_m$ determine each other, and $s_{m,m+1}\neq 0$ if
and only if $\gamma_m\neq 0$.

\medskip\noindent\emph{Step 2: collinear vertices.}
Let $p_m$ be a collinear vertex, $a_j<m<a_{j+1}$. By~\eqref{eq:gamma}, the
relation defining the transmission ratio $x_m$ in
Definition~\ref{def:transmission} is equivalent to
\begin{equation}\label{eq:gamma-collinear}
  \gamma_m=x_m\,\gamma_{m-1}.
\end{equation}
Moreover, for any numbers $s_{m-1,m}$ and $s_{m,m+1}$ there is a unique
number $t_m$ satisfying the equilibrium
condition~\eqref{eq:equilibrium-collinear}: its first two terms are
multiples of $p'_{j+1}-p'_j$, and $q_m-p_m$ is a non-zero multiple of this
vector, because $q_m$ lies on the same line and $q_m\neq p_m$.

\medskip\noindent\emph{Step 3: regular vertices.}
Consider the regular vertex $p'_j=p_{a_j}$. By~\eqref{eq:gamma}, the
equilibrium condition at $p'_j$ reads
\[
  \gamma_{a_j-1}\,(p'_{j-1}-p'_j)+\gamma_{a_j}\,(p'_{j+1}-p'_j)
  +\sum_{k=1}^{n-1}t_{a_j,k}\,(q'_{j,k}-p'_j)=0 .
\]
This is the equilibrium condition~\eqref{eq:equilibrium} at the vertex
$p'_j$ of the framed cycle $C'(p',q')$, with $\gamma_{a_j-1}$ and
$\gamma_{a_j}$ in place of the stresses on the two edges at $p'_j$. The
first part of the proof of Proposition~\ref{prop:ceva-stress} treats one
vertex and two arbitrary real numbers on its edges. It shows that the
condition above can be solved for the numbers $t_{a_j,k}$ if and only if
\begin{equation}\label{eq:gamma-regular}
  \gamma_{a_j}\,[\,p'_j\,p'_{j+1}\,q'_j\,]
  =\gamma_{a_j-1}\,[\,p'_{j-1}\,p'_j\,q'_j\,],
\end{equation}
and that the solution is unique.

\medskip\noindent\emph{Step 4: going around the cycle.}
By Steps~2 and~3, numbers $s_{m,m+1}$ can be completed to a stress on
$C(p,q)$ with transmission ratios $x_m$ if and only
if~\eqref{eq:gamma-collinear} holds at all collinear vertices
and~\eqref{eq:gamma-regular} holds at all regular vertices, and the frame
stresses are then unique. To combine these relations, set
\[
  \tau_j=\gamma_{a_j}\,[\,p'_j\,p'_{j+1}\,q'_j\,]
  \qquad\text{and}\qquad
  X_j=\prod_{a_j<m<a_{j+1}}x_m ,
\]
where $X_j=1$ if there is no collinear vertex between $p'_j$ and
$p'_{j+1}$. Applying~\eqref{eq:gamma-collinear} for all $m$ with
$a_j<m<a_{j+1}$ gives $\gamma_{a_{j+1}-1}=X_j\,\gamma_{a_j}$. Inserting this
into~\eqref{eq:gamma-regular} at the vertex $p'_{j+1}$ gives
\begin{equation}\label{eq:tau}
  \tau_{j+1}
  =X_j\,\gamma_{a_j}\,[\,p'_j\,p'_{j+1}\,q'_{j+1}\,]
  =X_j\,
   \frac{[\,p'_j\,p'_{j+1}\,q'_{j+1}\,]}{[\,p'_j\,p'_{j+1}\,q'_j\,]}\,
   \tau_j ,
\end{equation}
where the fraction is the $j$-th factor of $M\bigl(C'(p',q')\bigr)$.
Applying~\eqref{eq:tau} successively for $j=1,\ldots,r$ we obtain
\[
  \tau_{r+1}=M\bigl(C'(p',q')\bigr)\cdot\prod_{m}x_m\cdot\tau_1 ,
\]
and $\tau_{r+1}=\tau_1$, since the indices are taken modulo $r$.
\vspace{2mm}

Assume first that there is a stress with $s_{i,i+1}\neq 0$ for all $i$ and
with transmission ratios $x_m$. Then $\tau_1\neq 0$, and the last equation
gives $M\bigl(C'(p',q')\bigr)\cdot\prod_m x_m=1$. Moreover,
by~\eqref{eq:tau} the number $\tau_1$ determines all $\tau_j$, hence all
$\gamma_{a_j}$, and by~\eqref{eq:gamma-collinear} all remaining $\gamma_m$.
So all $s_{m,m+1}$ are determined by $\tau_1$, and they determine the frame
stresses. Hence the stress is unique up to a scalar factor.
\vspace{2mm}

Conversely, assume that $M\bigl(C'(p',q')\bigr)\cdot\prod_m x_m=1$. Set
$\tau_1=1$ and define $\tau_j$ for $j=2,\ldots,r+1$ by~\eqref{eq:tau}. Then
$\tau_{r+1}=1=\tau_1$, so the numbers $\tau_j$ are well defined modulo $r$.
Define $\gamma_{a_j}=\tau_j/[\,p'_j\,p'_{j+1}\,q'_j\,]$ for $j=1,\ldots,r$,
define $\gamma_m$ for $a_j<m<a_{j+1}$ by~\eqref{eq:gamma-collinear}, and set
$s_{m,m+1}=\gamma_m/c_m$. All these numbers are non-zero, and the
relations~\eqref{eq:gamma-collinear} and~\eqref{eq:gamma-regular} hold by
construction. Hence the numbers $s_{m,m+1}$ can be completed to a stress on
$C(p,q)$ with transmission ratios $x_m$.
\end{proof}

\begin{corollary}\label{cor:phantom-factors}
Let $\hat p_{i,j_k}$ be a vertex added in an elementary phantomisation, and
consider a phantomised self-stress as in
Definition~\ref{def:phantomstress}, with $s_{i,j_k}\neq 0$ and
$x_k\neq 0,1$. Let a cycle pass through $\hat p_{i,j_k}$ and $p_{j_k}$, with the third edge
at $\hat p_{i,j_k}$ as frame edge. Then $\hat p_{i,j_k}$ is a collinear
vertex of this cycle, and the transmission ratio at $\hat p_{i,j_k}$ is
\[
\begin{array}{ll}
  x_k & \text{if the cycle runs from $p_{j_k}$ to $p_{i,L}$,}\\[2pt]
  1-x_k & \text{if the cycle runs from $p_{j_k}$ to $p_{i,R}$,}\\[2pt]
  1/x_k & \text{if the cycle runs from $p_{i,L}$ to $p_{j_k}$,}\\[2pt]
  1/(1-x_k) & \text{if the cycle runs from $p_{i,R}$ to $p_{j_k}$.}
\end{array}
\]
In particular, it does not depend on $\lambda_k$.
\end{corollary}

\begin{proof}
Write $\hat p=\hat p_{i,j_k}$, $s=s_{i,j_k}$, $\lambda=\lambda_k$ and
$x=x_k$. The three neighbours of $\hat p$ are $p_{j_k}$ and the two copies
$p_{i,L}$, $p_{i,R}$ of $p_i$, which lie on the line through $p_i$ and
$p_{j_k}$ and are different from $\hat p$. So $\hat p$ is a collinear
vertex. Since $\hat p=(1-\lambda)p_i+\lambda p_{j_k}$, we have
\[
  p_{j_k}-\hat p=(1-\lambda)(p_{j_k}-p_i),
  \qquad
  p_i-\hat p=-\lambda\,(p_{j_k}-p_i).
\]
With the stresses of Definition~\ref{def:phantomstress}, the forces
at $\hat p$ in the edges to $p_{j_k}$, $p_{i,L}$ and $p_{i,R}$ are therefore
\[
  s\,(p_{j_k}-p_i),\qquad -x\,s\,(p_{j_k}-p_i),\qquad
  -(1-x)\,s\,(p_{j_k}-p_i).
\]
By Definition~\ref{def:transmission}, the transmission ratio is minus the
ratio of the force in the outgoing edge to the force in the incoming edge.
This gives the four values in the statement.
\end{proof}




%

\begin{remark}\label{rem:frame-on-line}
The Ceva coefficient does not change if a frame point $q_{i,k}$ is replaced
by another point $q\neq p_i$ on the line through $p_i$ and $q_{i,k}$: the
two brackets containing $q_{i,k}$, one in the numerator and one in the
denominator, are multiplied by the same factor. In particular, for a cycle in a phantom, every frame point that is an added
vertex $\hat p_{i,j_k}$ may be replaced by $p_{j_k}$ if it is a frame point
at a copy of $p_i$, and by $p_i$ if it is a frame point at $p_{j_k}$. Hence
the Ceva coefficient of the reduced cycle depends only on the framework
$G(p)$ and not on the numbers $\lambda_k$.
\end{remark}

\begin{remark}\label{rem:turning}
A cycle in a phantom can also pass through an added vertex
$\hat p_{i,j_k}$ from one copy of $p_i$ to the other, that is, from
$p_{i,L}$ to $p_{i,R}$ or back. We say that such a cycle \emph{turns} at
$\hat p_{i,j_k}$. The two neighbours of $\hat p_{i,j_k}$ on the cycle are
then the same point of $\mathbb{R}^n$, so the reduced cycle has an edge with
coinciding endpoints. This is excluded by the assumption in
Definition~\ref{def:collinear-vertex}, and
Proposition~\ref{prop:collinear} does not apply directly. We treat this case
in Definition~\ref{def:ceva-general}, Proposition~\ref{prop:collinear-general}
and Corollary~\ref{cor:turning} below.
\end{remark}

\begin{definition}\label{def:ceva-general}
Let $C(p,q)$ be a framed cycle with collinear vertices as in
Definition~\ref{def:collinear-vertex}, but now we only assume that it has
at least one regular vertex, and we make no assumptions on the reduced
cycle. Let $p'_1,\ldots,p'_r$ be the regular vertices of $C(p,q)$ in their
cyclic order, with frame points $q'_1,\ldots,q'_r$. All vertices of the
cycle between $p'_j$ and $p'_{j+1}$ are collinear vertices, so this part of
the cycle lies on one line $\ell_j$. Choose two distinct points $\xi_j$,
$\eta_j$ on $\ell_j$. The \emph{Ceva coefficient of the reduced cycle} is
\[
  M(C')=\prod_{j=1}^{r}
        \frac{[\,\xi_j\,\eta_j\,q'_{j+1}\,]}{[\,\xi_j\,\eta_j\,q'_j\,]},
\]
where the indices are taken modulo $r$.
\end{definition}

\begin{remark}\label{rem:ceva-general}
The number $M(C')$ does not depend on the choice of the points $\xi_j$,
$\eta_j$. Indeed, let $o$ be a point of $\ell_j$ and let $d$ be a direction
vector of $\ell_j$. A bracket is an affine function of each of its
arguments, and it vanishes when two arguments coincide. Hence
\[
  [\,o+\alpha d\;\;o+\beta d\;\;q\,]=(\beta-\alpha)\,[\,o\;\;o+d\;\;q\,]
\]
for all real $\alpha$, $\beta$ and all $q=(q_1,\ldots,q_{n-1})$. So another
choice of the two points multiplies the numerator and the denominator of the
$j$-th factor by the same number. If $p'_j\neq p'_{j+1}$, we can take
$\xi_j=p'_j$ and $\eta_j=p'_{j+1}$. Therefore, under the assumptions of
Definition~\ref{def:collinear-vertex}, $M(C')$ is the Ceva coefficient of
the reduced framed cycle in the sense of
Definition~\ref{def:ceva-coefficient}.
\end{remark}

\begin{proposition}\label{prop:collinear-general}
Let $C(p,q)$ be a framed cycle with collinear vertices in $\mathbb{R}^n$
that has at least one regular vertex, with no assumptions on the reduced
cycle, and for every collinear vertex $p_m$ let a real number $x_m\neq 0$ be
given. Then there exists a stress on $C(p,q)$ with $s_{i,i+1}\neq 0$ for all
$i$ and with transmission ratio $x_m$ at every collinear vertex $p_m$ if and
only if
\[
  M(C')\cdot\prod_{m}x_m=1,
\]
where $M(C')$ is defined in Definition~\ref{def:ceva-general}. In this case
the stress is unique up to a scalar factor.
\end{proposition}

\begin{proof}
We repeat the proof of Proposition~\ref{prop:collinear} with the following
changes. Let $d_j$ be a direction vector of the line $\ell_j$. Consecutive
vertices of the cycle are distinct points, so in Step~1 we have
\[
  p_{m+1}-p_m=c_m\,d_j \qquad\text{for } a_j\le m<a_{j+1}
\]
with real numbers $c_m\neq 0$, and
\[
  [\,p_{a_j-1}\,p'_j\,q'_j\,]=c_{a_j-1}\,[\,p'_j-d_{j-1}\;\;p'_j\;\;q'_j\,],
  \qquad
  [\,p'_j\,p_{a_j+1}\,q'_j\,]=c_{a_j}\,[\,p'_j\;\;p'_j+d_j\;\;q'_j\,].
\]
The left-hand sides are non-zero, so the brackets on the right are non-zero;
they play the role of $[\,p'_{j-1}\,p'_j\,q'_j\,]$ and
$[\,p'_j\,p'_{j+1}\,q'_j\,]$. We set $\gamma_m=c_m\,s_{m,m+1}$, so that
$s_{m,m+1}\,(p_{m+1}-p_m)=\gamma_m\,d_j$. Step~2 does not change: the
relation defining the transmission ratio is again equivalent to
$\gamma_m=x_m\,\gamma_{m-1}$. In Step~3 the equilibrium condition at $p'_j$
reads
\[
  -\gamma_{a_j-1}\,d_{j-1}+\gamma_{a_j}\,d_j
  +\sum_{k=1}^{n-1}t_{a_j,k}\,(q'_{j,k}-p'_j)=0 ,
\]
and by the first part of the proof of Proposition~\ref{prop:ceva-stress},
applied to the points $p'_j-d_{j-1}$, $p'_j$, $p'_j+d_j$, it can be solved
for the numbers $t_{a_j,k}$ if and only if
\[
  \gamma_{a_j}\,[\,p'_j\;\;p'_j+d_j\;\;q'_j\,]
  =\gamma_{a_j-1}\,[\,p'_j-d_{j-1}\;\;p'_j\;\;q'_j\,].
\]
In Step~4 we set $\tau_j=\gamma_{a_j}\,[\,p'_j\;\;p'_j+d_j\;\;q'_j\,]$ and
get
\[
  \tau_{j+1}=X_j\,
  \frac{[\,p'_{j+1}-d_j\;\;p'_{j+1}\;\;q'_{j+1}\,]}
       {[\,p'_j\;\;p'_j+d_j\;\;q'_j\,]}\,\tau_j .
\]
Both $(p'_{j+1}-d_j,\,p'_{j+1})$ and $(p'_j,\,p'_j+d_j)$ are pairs of points
of $\ell_j$ that differ by the vector $d_j$. So by
Remark~\ref{rem:ceva-general} the fraction is the $j$-th factor of
$M(C')$. The rest of the proof does not change.
\end{proof}

\begin{corollary}\label{cor:turning}
In the setting of Corollary~\ref{cor:phantom-factors}, let a cycle turn at
$\hat p_{i,j_k}$, with the edge to $p_{j_k}$ as frame edge. Then
$\hat p_{i,j_k}$ is a collinear vertex of this cycle, and the transmission
ratio at $\hat p_{i,j_k}$ is
\[
\begin{array}{ll}
  -(1-x_k)/x_k & \text{if the cycle runs from $p_{i,L}$ to $p_{i,R}$,}\\[2pt]
  -x_k/(1-x_k) & \text{if the cycle runs from $p_{i,R}$ to $p_{i,L}$.}
\end{array}
\]
The part of the cycle from $p_{i,L}$ to $p_{i,R}$ lies on the line
$p_ip_{j_k}$, and we can take the points $p_i$ and $p_{j_k}$ on it. So this
part contributes to $M(C')$ the factor
\[
  \frac{[\,p_i\,p_{j_k}\,q_R\,]}{[\,p_i\,p_{j_k}\,q_L\,]},
\]
where $q_L$ and $q_R$ are the frame points at $p_{i,L}$ and at $p_{i,R}$.
In particular, it does not depend on $\lambda_k$.
\end{corollary}

\begin{proof}
The forces at $\hat p_{i,j_k}$ in the edges to $p_{i,L}$ and to $p_{i,R}$
are $-x_k\,s_{i,j_k}(p_{j_k}-p_i)$ and $-(1-x_k)\,s_{i,j_k}(p_{j_k}-p_i)$,
see the proof of Corollary~\ref{cor:phantom-factors}. By
Definition~\ref{def:transmission}, the transmission ratio is minus the ratio
of the force in the outgoing edge to the force in the incoming edge. The
second statement is Definition~\ref{def:ceva-general} for
$\xi_j=p_i$, $\eta_j=p_{j_k}$.
\end{proof}

\section{Geometric-combinatorial system}\label{sec:system}

In this section we collect the equations of the previous two sections into
one system that describes the self-stresses of a framework.

\subsection{Phantom variables and the equation of a cycle}

Let $\Phi(G(p))$ be a phantomisation of a framework $G(p)$ in
$\mathbb{R}^n$. We say that a vertex of $\Phi(G(p))$ is \emph{added} if it
is one of the vertices $\hat p_{i,j_k}$ created by the elementary
phantomisations, and that it is \emph{regular} otherwise. Every added
vertex $v$ has exactly three edges. At the moment when $v=\hat p_{i,j_k}$ is
created they lead to $p_{j_k}$, to $p_{i,L}$ and to $p_{i,R}$; we call them
the \emph{outer}, the \emph{left} and the \emph{right} edge of $v$. Later
elementary phantomisations can replace the other endpoint of such an edge
by a new vertex; the edge keeps its name.

\begin{lemma}\label{lem:cycles-in-phantom}
Let $G(p)$ be a framework in $\mathbb{R}^n$ in which every vertex has degree
at least $n+1$ and non-hypercollinear edges, and let $\Phi(G(p))$ be a
phantom of $G(p)$.
\begin{enumerate}
\item[(i)] Every regular vertex of $\Phi(G(p))$ has degree $n+1$ and
  non-hypercollinear edges.
\item[(ii)] For every added vertex $v$ the three neighbours of $v$ lie on
  one line through $v$ and are different from $v$; the neighbour on the
  outer edge and the neighbours on the left and on the right edge lie on
  different sides of $v$.
\item[(iii)] Let $C$ be a cycle of $\Phi(G(p))$, and take as frame edges at
  every vertex of $C$ all the edges of $\Phi(G(p))$ at this vertex that do
  not belong to $C$. Then the regular vertices of $C$ are regular and the
  added vertices of $C$ are collinear in the sense of
  Definition~\ref{def:collinear-vertex}, and $C$ has at least one regular
  vertex. If, moreover, $C$ passes through the outer edge of each of its
  added vertices, then the assumptions of
  Definition~\ref{def:collinear-vertex} on the reduced cycle hold.
\end{enumerate}
\end{lemma}

\begin{proof}
(i) and (ii). Consider an elementary phantomisation at $p_i$. A neighbour
$w$ of $p_i$ gets a new neighbour instead of $p_i$: one of the copies of
$p_i$, which is placed at the point $p_i$, or the vertex added on the edge
$p_iw$, which lies between $w$ and $p_i$. So the direction of this
edge at $w$ does not change, and its other endpoint stays on the same side
of $w$. The copies $p_{i,L}$ and $p_{i,R}$ have $|L(p_i)|+n\ge n+1$ and
$|R(p_i)|+n\ge n+1$ edges, and these edges have the directions of pairwise
different edges of $p_i$. Finally, $\hat p_{i,j_k}$ lies between $p_i$ and
$p_{j_k}$, so (ii) holds for it. Hence (ii) and the property that every
regular vertex has degree at least $n+1$ and non-hypercollinear edges are
preserved by elementary phantomisations. In a phantom all degrees are at
most $n+1$, and (i) follows.
\vspace{2mm}

(iii) Let $u$ be a regular vertex of $C$. By (i) it has $n-1$ frame edges,
and any $n$ of the $n+1$ vectors from $u$ to its neighbours are linearly
independent. So the two brackets in Definition~\ref{def:collinear-vertex}
are non-zero, and $u$ is a regular vertex of the framed cycle. Let $v$ be an
added vertex of $C$. By (ii) it is a collinear vertex. Suppose that all
vertices of $C$ are added, and let $v$ be the one that was created last. Two
of the three edges of $v$ belong to $C$, so the other endpoint of its left
edge or of its right edge is on $C$. When $v$ was created, this endpoint was
a copy of $p_i$, which is a regular vertex. If it was replaced later, then
it was replaced by a regular vertex or by an added vertex created after
$v$. This is a contradiction, so $C$ has a regular vertex.
\vspace{2mm}

Now let $C$ pass through the outer edge of each of its added vertices.
Then by (ii) the two neighbours of an added vertex $v$ on $C$ lie on
different sides of $v$. Therefore on every part of $C$ that consists of
added vertices the points move monotonically along a line. If $C$ had
exactly one regular vertex $u$, then $C$ would move monotonically along a
line and return to its starting point, which is impossible. If $C$ had
exactly two regular vertices $u$ and $u'$, then both parts of $C$ between
them would lie on the line through $u$ and $u'$, and two edges at $u$ would
have the same direction, which contradicts (i). So the reduced cycle has at
least three vertices, and by monotonicity the endpoints of each of its edges
are distinct points.
\end{proof}

\begin{definition}\label{def:phantom-variable}
Let $\sigma$ be a self-stress of $\Phi(G(p))$, and let $v$ be an added
vertex such that $\sigma$ is non-zero on the outer edge of $v$. Denote by
$f_v\neq 0$ the force of $\sigma$ acting on $v$ along its outer edge. The
forces acting on $v$ along its left and right edges are parallel to $f_v$,
and the three forces sum up to zero. So the forces along the left and along
the right edge are, respectively,
\[
  -x_v\,f_v\qquad\text{and}\qquad -(1-x_v)\,f_v
\]
for a unique real number $x_v$. We call $x_v$ the \emph{phantom variable} of
$\sigma$ at $v$.
\end{definition}

For an elementary phantomisation and $\sigma=\Phi(s)$ the phantom variable
at $\hat p_{i,j_k}$ is the number $x_k$ of
Definition~\ref{def:phantomstress}; see the proof of
Corollary~\ref{cor:phantom-factors}. In what follows we also write
$x_{i,j}$ for the phantom variable at $\hat p_{i,j}$. Note that $\sigma$ is
non-zero on the three edges of $v$ if and only if $x_v\neq 0,1$.

\begin{definition}\label{def:X}
Let $C$ be an oriented cycle of $\Phi(G(p))$. We say that $C$ \emph{turns}
at an added vertex $v$ if it passes through the left and the right edge of
$v$ (see Remark~\ref{rem:turning}). Let a real number $x_v\neq 0,1$ be given
for every added vertex $v$ on $C$. Set
\[
  t_v(C)=
  \begin{cases}
    x_v & \text{if $C$ passes from the outer edge of $v$ to its left edge,}\\
    1-x_v & \text{if $C$ passes from the outer edge of $v$ to its right edge,}\\
    1/x_v & \text{if $C$ passes from the left edge of $v$ to its outer edge,}\\
    1/(1-x_v) & \text{if $C$ passes from the right edge of $v$ to its outer edge,}\\
    -(1-x_v)/x_v & \text{if $C$ passes from the left edge of $v$ to its right edge,}\\
    -x_v/(1-x_v) & \text{if $C$ passes from the right edge of $v$ to its left edge.}
  \end{cases}
\]
The \emph{combinatorial coefficient} of $C$ is
\[
  X(C)=\prod_{v}t_v(C),
\]
where the product is taken over all added vertices on $C$ (and $X(C)=1$ if
there are none).
\end{definition}

By Corollaries~\ref{cor:phantom-factors} and~\ref{cor:turning}, $t_v(C)$ is
the transmission ratio at $v$ of a self-stress with phantom variable $x_v$;
in the last two cases the cycle turns at $v$. The coefficient $X(C)$ is, up
to the sign, a product of factors $x_v^{\pm1}$ and $(1-x_v)^{\pm 1}$; which
factors occur is determined by the graph of the phantom and by the cycle,
and does not depend on the positions of the points.

In the following theorem, as in Lemma~\ref{lem:cycles-in-phantom}, the frame edges at a vertex
of a cycle $C$ of $\Phi(G(p))$ are the edges of $\Phi(G(p))$ at this vertex that do not belong to
$C$; in particular, an edge of $\Phi(G(p))$ that joins two vertices of $C$
and does not belong to $C$ is a frame edge at both of its endpoints. If $C$ does not turn at added vertices, then its reduced cycle is a
framed cycle, and $M(C')$ is its Ceva coefficient in the sense of
Definition~\ref{def:ceva-coefficient}. If $C$ turns at an added vertex, the
corresponding factors of $X(C)$ and of $M(C')$ are given in
Corollary~\ref{cor:turning}. If the orientation of $C$ is reversed, then both
$X(C)$ and $M(C')$ are replaced by their inverses, so the
equation~\eqref{eq:system} below does not depend on the orientation. By the \emph{cycle space} of a graph we mean the group of its integer
$1$-cycles, that is, its first homology group with integer coefficients.
For a connected graph with $V$ vertices and $E$ edges it is a free abelian
group of rank $E-V+1$; a basis is formed by the fundamental cycles of a
spanning tree.

\begin{theorem}\label{thm:system}
Let $G(p)$ be a framework in $\mathbb{R}^n$ in which every vertex has degree
at least $n+1$ and non-hypercollinear edges, and let $\Phi(G(p))$ be a
phantom of $G(p)$.
\begin{enumerate}
\item[(i)] Let $s$ be a self-stress of $G(p)$ such that $\Phi(s)$ is
  non-zero on all edges of $\Phi(G(p))$, and let $x_v$ be the phantom
  variables of $\Phi(s)$. Then $x_v\neq 0,1$ for all added vertices $v$, and
  for every cycle $C$ of $\Phi(G(p))$ we have
  \begin{equation}\label{eq:system}
    X(C)\cdot M(C')=1 ,
  \end{equation}
  where $M(C')$ is the Ceva coefficient of the reduced cycle of $C$
  (Definition~\ref{def:ceva-general}).
\item[(ii)] Conversely, let the graph of $\Phi(G(p))$ be connected, and let
  a real number $x_v\neq 0,1$ be given for every added vertex $v$.
  Suppose that~\eqref{eq:system} holds for all cycles $C$ of a family of
  cycles generating the cycle space of the graph of $\Phi(G(p))$. Then $G(p)$ has a self-stress $s$ such that
  $\Phi(s)$ is non-zero on all edges and has the phantom variables $x_v$.
  This self-stress is unique up to a scalar factor.
\end{enumerate}
\end{theorem}

Let us say in words what Theorem~\ref{thm:system} means. A phantom replaces
the equilibrium condition at a vertex of high degree by equilibrium
conditions at vertices of degree $n+1$ and at added vertices, at the cost of
one variable for each added vertex. Once the variables are fixed, the
equilibrium condition at every vertex of the phantom has a solution that is
unique up to a factor, and a self-stress exists if and only if these local
solutions can be glued together; this is a multiplicative condition on
cycles. The theorem does not say how to eliminate the variables $x_v$: in
Sections~\ref{sec:eight} and~\ref{sec:ten} we do this by hand, and we return
to this question in Section~\ref{sec:further}.

\begin{remark}\label{rem:scope}
Theorem~\ref{thm:system} describes only the self-stresses $s$ for which
$\Phi(s)$ is non-zero on all edges of the phantom. Let $s$ be non-zero on all
edges of $G(p)$. If all vertices of $G$ have degree at most $n+2$, then
$|L(p_i)|=|R(p_i)|=1$ in every elementary phantomisation, and $\Phi(s)$ is
non-zero on all edges. Indeed, if $a_k=0$ in~\eqref{eq:split}, then the
vectors from $p_i$ to the point of $L(p_i)$ and to the $n-1$ points
$p_{j_m}$, $m\neq k$, are linearly dependent, which is impossible for
non-hypercollinear edges; the equilibrium condition at $p_{i,R}$ excludes
$a_k=s_{i,j_k}$ in the same way.

If $L(p_i)$ or $R(p_i)$ has more than one
element, this argument does not work: $a_k$ vanishes when the sum of the
forces in the edges to $L(p_i)$ lies in the hyperplane spanned by the vectors
$p_{j_m}-p_i$, $m\neq k$. So in general the condition on $\Phi(s)$ depends on
the choice of the phantom. The self-stresses that vanish on some edges of
$G(p)$ are not described by Theorem~\ref{thm:system} either; see
Remark~\ref{rem:ten-partial} for an example.
\end{remark}

For the proof of the second part of Theorem~\ref{thm:system} we need the following general statement;
it is a version of the fact that a multiplicative $1$-form on a graph is
exact if and only if its products along cycles are equal to~$1$,
cf.~\cite{KarpenkovMueller2021,KMPSSS2022}.

\begin{lemma}\label{lem:gluing}
Let $H$ be a connected graph. For every vertex $u$ of $H$ denote by $E(u)$
the set of edges at $u$, and let $c_u$ be a function on $E(u)$ with non-zero
real values. For an edge $e=uw$ put $\rho(u,w)=c_u(e)/c_w(e)$, and for an
oriented cycle $C=(u_1,\ldots,u_N)$ of $H$ with edges $e_m=u_mu_{m+1}$
(indices modulo $N$) put
\[
  \mu(C)=\prod_{m=1}^{N}\rho(u_m,u_{m+1})
        =\prod_{m=1}^{N}\frac{c_{u_m}(e_m)}{c_{u_m}(e_{m-1})} .
\]
Then the following two statements are equivalent:
\begin{itemize}
\item there exists a function $\sigma$ on the edges of $H$ with non-zero
  real values such that for every vertex $u$ the restriction of $\sigma$ to
  $E(u)$ is proportional to $c_u$;
\item $\mu(C)=1$ for all cycles $C$ of a family generating the cycle space
  of $H$.
\end{itemize}
The function $\sigma$ is unique up to a scalar factor.
\end{lemma}

\begin{proof}
A function $\sigma$ as in the lemma is the same as a choice of numbers
$\kappa_u\neq 0$, one for each vertex, such that
$\kappa_u\,c_u(e)=\kappa_w\,c_w(e)$ for every edge $e=uw$; the
correspondence is given by $\sigma(e)=\kappa_u\,c_u(e)$. The condition on
the numbers $\kappa_u$ reads
\begin{equation}\label{eq:kappa}
  \kappa_w=\rho(u,w)\,\kappa_u \qquad\text{for every edge } uw .
\end{equation}
For a walk $W=(u_0,u_1,\ldots,u_N)$ in $H$ put
$\rho(W)=\prod_{m=1}^{N}\rho(u_{m-1},u_m)$. Since $\rho(w,u)=1/\rho(u,w)$,
for a closed walk the number $\rho(W)$ depends only on the $1$-cycle of
$W$, and it is multiplicative with respect to the addition of $1$-cycles.
\vspace{2mm}

If numbers $\kappa_u$ with~\eqref{eq:kappa} exist, then
$\mu(C)=\prod_m\kappa_{u_{m+1}}/\kappa_{u_m}=1$ for every cycle $C$.
Conversely, let $\mu(C)=1$ for all cycles of a family generating the cycle
space. Then $\rho(W)=1$ for every closed walk $W$. Fix a vertex $u_0$, and
for a vertex $w$ let $\kappa_w=\rho(W)$ for a walk $W$ from $u_0$ to $w$.
This number does not depend on the choice of the walk, and the numbers
$\kappa_w$ satisfy~\eqref{eq:kappa}. Finally, by~\eqref{eq:kappa} all
$\kappa_w$ are determined by $\kappa_{u_0}$, since $H$ is connected.
\end{proof}

\begin{proof}[Proof of Theorem~\ref{thm:system}]
(i) By Theorem~\ref{thm:phantom-isomorphism}, $\sigma=\Phi(s)$ is a
self-stress of $\Phi(G(p))$. Let $C$ be a cycle. By
Lemma~\ref{lem:cycles-in-phantom} it is a framed cycle with collinear
vertices which has a regular vertex. The edges of $\Phi(G(p))$ at a vertex of $C$ are the two
edges of $C$ and the frame edges at this vertex, so the values of $\sigma$
on these edges form a stress on the framed cycle; it is non-zero on all
edges of $C$. Let $v$ be an added vertex on $C$. The forces acting on $v$
along its outer, left and right edges are $f_v$, $-x_vf_v$ and
$-(1-x_v)f_v$, and they are non-zero; so $x_v\neq 0,1$. By
Definition~\ref{def:transmission}, the transmission ratio at $v$ is minus
the ratio of the force in the outgoing edge to the force in the incoming
edge, which is $t_v(C)$. Now Proposition~\ref{prop:collinear-general} gives
$M(C')\cdot X(C)=1$.

\medskip

(ii) For every vertex $u$ of $\Phi(G(p))$ we define a function $c_u$ on the
set $E(u)$ of edges at $u$.
\begin{itemize}
\item Let $u$ be a regular vertex. By
  Lemma~\ref{lem:cycles-in-phantom}, it has $n+1$ edges $uw$, and any $n$ of
  the vectors $p_w-p_u$ are linearly independent. So the linear relations
  $\sum_{w}c(uw)\,(p_w-p_u)=0$ form a one-dimensional space, and all
  coefficients of a non-zero relation are non-zero. Let $c_u$ be such a
  relation.
\item Let $u=v$ be an added vertex, and let $d\neq 0$ be a vector on the
  line of its edges. We define $c_v$ by
  \[
    c_v(e)\,(p_w-p_v)=d,\quad -x_v\,d,\quad -(1-x_v)\,d
  \]
  for the outer, the left and the right edge $e=vw$, respectively. Its
  values are non-zero, since $x_v\neq 0,1$.
\end{itemize}
By construction, a function $\sigma$ on the edges of $\Phi(G(p))$ with
non-zero values is a self-stress with phantom variables $x_v$ if and only
if for every vertex $u$ its restriction to $E(u)$ is proportional to $c_u$.
\vspace{2mm}

Let $C=(u_1,\ldots,u_N)$ be a cycle with edges $e_m=u_mu_{m+1}$. We claim
that
\begin{equation}\label{eq:mu-XM}
  \mu(C)=1 \quad\Longleftrightarrow\quad X(C)\cdot M(C')=1 ,
\end{equation}
where $\mu(C)$ is defined in Lemma~\ref{lem:gluing}. Indeed, going around
the cycle we see that $\mu(C)=1$ if and only if there are non-zero numbers
$s_m$ on the edges $e_m$ with
$s_m/s_{m-1}=c_{u_m}(e_m)/c_{u_m}(e_{m-1})$ for all~$m$. At a regular vertex
$u_m$ this relation holds if and only if $s_{m-1}$ and $s_m$ can be
completed by numbers on the frame edges to a solution of the equilibrium
condition at $u_m$. At an added vertex $u_m=v$ it holds if and only if the
transmission ratio is $t_v(C)$, and the number on the frame edge is then
uniquely determined. So such numbers $s_m$ exist if and only if the framed
cycle $C$ has a stress with $s_m\neq 0$ for all $m$ and with transmission
ratios $t_v(C)$. By Proposition~\ref{prop:collinear-general} this is
equivalent to $M(C')\cdot X(C)=1$.
\vspace{2mm}

By~\eqref{eq:mu-XM} and the assumption of the theorem, $\mu(C)=1$ for all
cycles of a family generating the cycle space. By Lemma~\ref{lem:gluing}
there is a function $\sigma$, unique up to a scalar factor, whose
restriction to every $E(u)$ is proportional to $c_u$. As we have seen,
$\sigma$ is a self-stress of $\Phi(G(p))$, non-zero on all edges, with
phantom variables $x_v$. By Theorem~\ref{thm:phantom-isomorphism} there is a
unique self-stress $s$ of $G(p)$ with $\Phi(s)=\sigma$.
\end{proof}

\begin{remark}\label{rem:splitting}
The system of equations~\eqref{eq:system} splits into a combinatorial part
and a geometric part. Writing~\eqref{eq:system} as
\[
  \frac{1}{X(C)}=M(C'),
\]
we have on the left, up to the sign, a product of factors $x_v^{\pm 1}$ and
$(1-x_v)^{\pm 1}$, which is determined by the graph $G$, by the choice of the
phantom and by the cycle. On the right we have the Ceva coefficient of the
reduced cycle. It is projectively invariant
(Corollary~\ref{cor:ceva-invariant}), and by Remark~\ref{rem:frame-on-line}
and Corollary~\ref{cor:turning} it is determined by the framework $G(p)$.

So every equation of the system is an equation for a cycle, and it is
projectively invariant, although the brackets in which it is written are
not (Remark~\ref{rem:bracket-not-invariant}). In particular, projectively
equivalent frameworks have the same system~\eqref{eq:system}, and hence the
same solutions $x_v$.
\end{remark}

\begin{remark}\label{rem:few-equations}
Only a few equations are needed to find all the variables $x_v$. The
number of equations in Theorem~\ref{thm:system}(ii) is the rank of the cycle
space of the phantom, but we do not need all of them. Heuristically, the reason is
that the equilibrium conditions of a framework are linearly dependent: for
every stress the sum of the forces at all vertices is zero, and so is the
sum of their moments, because the two forces of an edge are opposite and act
along the same line. These relations correspond to the trivial infinitesimal
motions, so there are $n(n+1)/2$ of them in $\mathbb{R}^n$. In the example
of Section~\ref{sec:eight} the cycle space of the phantom has rank eight and
there are four phantom variables, while two equations in one variable are
sufficient (see Proposition~\ref{prop:eight}). In the example of
Section~\ref{sec:ten} the rank is twelve and there are eight phantom variables,
while six equations in five variables are sufficient (see
Proposition~\ref{prop:ten}).
\end{remark}

\begin{remark}
Taking the logarithms of the absolute values in~\eqref{eq:system} we get a
system of equations that is linear in the numbers $\log|x_v|$ and
$\log|1-x_v|$. This may be interesting to consider for some particular
cases.
\end{remark}

\section{A first example: a framework on eight vertices}\label{sec:eight}

Before we turn to the graph on ten vertices, we work out a smaller example in
which all steps can be followed by hand. Let $G_8$ be the graph with vertices $v_1,\ldots,v_8$ and the $13=2\cdot 8-3$
edges
\[
  v_1v_j,\ v_2v_j\ (j=3,4,5,6),\qquad v_3v_7,\ v_4v_7,\ v_5v_8,\ v_6v_8,\ v_7v_8 ;
\]
see Figure~\ref{fig:eight-graph} on the left. The vertices $v_1$, $v_2$ have degree $4$ and the others have degree $3$. The
graph $G_8$ is generically isostatic in the plane. Removing $v_1$ and $v_2$
leaves a tree, so every cycle of $G_8$ passes through a vertex of degree $4$:
no equation of our system is free of phantom variables. Throughout this section
$G_8(p)$ is a framework in the plane on $G_8$ such that every vertex has
non-hypercollinear edges, and $[\,i\,j\,k\,]=[\,p_i\,p_j\,p_k\,]$.

We perform elementary phantomisations at $p_1$ and $p_2$ with
\[
  C(p_i)=(p_3,p_5),\qquad L(p_i)=\{p_4\},\qquad R(p_i)=\{p_6\}\qquad(i=1,2).
\]
The phantom is shown in Figure~\ref{fig:eight-graph} on the right. It has $14$ vertices, all of degree $3$, and $21$ edges; its phantom
variables are $x_{1,3}$, $x_{1,5}$, $x_{2,3}$, $x_{2,5}$.

\newcommand{\eightcoords}[1]{%
  \coordinate (v1) at (90:3.4);  \coordinate (v2) at (270:3.4);
  \coordinate (v4) at (125:3.4); \coordinate (v6) at (55:3.4);
  \coordinate (v7) at (190:3.4); \coordinate (v8) at (350:3.4);
  \coordinate (v3) at (220:3.4); \coordinate (v5) at (320:3.4);
  \coordinate (1L) at ($(v1)+(-#1,0)$); \coordinate (1R) at ($(v1)+(#1,0)$);
  \coordinate (2L) at ($(v2)+(-#1,0)$); \coordinate (2R) at ($(v2)+(#1,0)$);
  \coordinate (h13) at ($(v1)!0.3!(v3)$); \coordinate (h15) at ($(v1)!0.3!(v5)$);
  \coordinate (h23) at ($(v2)!0.45!(v3)$); \coordinate (h25) at ($(v2)!0.45!(v5)$);
}
\newcommand{\eightphantomedges}[1]{%
  \foreach \i/\a/\b in {1/3/5,2/3/5} {
    \draw (\i L)--(v4); \draw (\i R)--(v6);
    \foreach \j in {\a,\b} {
      \draw (\i L)--($(h\i\j)+(-0.4*#1,0)$);
      \draw (\i R)--($(h\i\j)+(0.4*#1,0)$);
      \draw (h\i\j)--(v\j);
    }
  }
  \draw (v3)--(v7)--(v4); \draw (v5)--(v8)--(v6); \draw (v7)--(v8);
}
\newcommand{\eightphantomvertices}[1]{%
  \foreach \v in {v3,v4,v5,v6,v7,v8,1L,1R,2L,2R} \fill (\v) circle (#1);
  \foreach \v in {h13,h15,h23,h25} \draw[fill=white,line width=0.5pt] (\v) circle (#1);
}

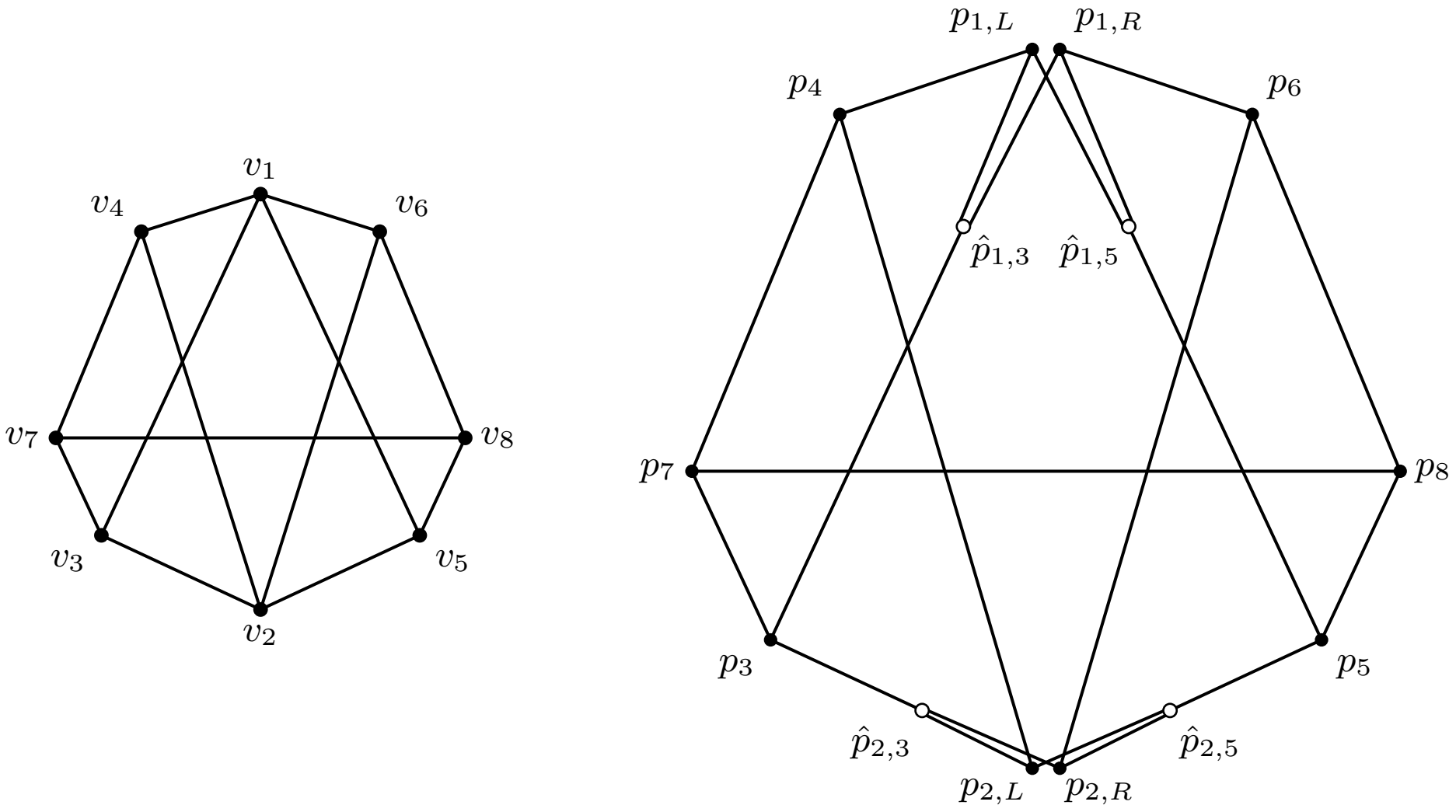
\begin{figure}[ht]
\centering
\begin{tikzpicture}[scale=0.52, baseline=(current bounding box.center), line width=0.75pt, every node/.style={font=\small}]
  \eightcoords{0}
  \foreach \j in {3,4,5,6} { \draw (v1)--(v\j); \draw (v2)--(v\j); }
  \draw (v3)--(v7)--(v4); \draw (v5)--(v8)--(v6); \draw (v7)--(v8);
  \foreach \v in {1,...,8} \fill (v\v) circle (3.4pt);
  \node[above] at (v1) {$v_1$}; \node[below] at (v2) {$v_2$};
  \node[above left] at (v4) {$v_4$}; \node[above right] at (v6) {$v_6$};
  \node[below left] at (v3) {$v_3$}; \node[below right] at (v5) {$v_5$};
  \node[left] at (v7) {$v_7$}; \node[right] at (v8) {$v_8$};
\end{tikzpicture}
\qquad
\begin{tikzpicture}[scale=0.9, baseline=(current bounding box.center), line width=0.75pt, every node/.style={font=\small}]
  \eightcoords{0.13}
  \eightphantomedges{0.13}
  \eightphantomvertices{1.8pt}
  \node[above left]  at (1L) {$p_{1,L}$}; \node[above right] at (1R) {$p_{1,R}$};
  \node[below left, inner sep=1pt]  at ($(2L)+(0,-0.05)$) {$p_{2,L}$}; \node[below right, inner sep=1pt] at ($(2R)+(0,-0.05)$) {$p_{2,R}$};
  \node[above left] at (v4) {$p_4$}; \node[above right] at (v6) {$p_6$};
  \node[below left] at (v3) {$p_3$}; \node[below right] at (v5) {$p_5$};
  \node[left] at (v7) {$p_7$}; \node[right] at (v8) {$p_8$};
  \node[below right, inner sep=1.5pt] at (h13) {$\hat p_{1,3}$};
  \node[below left, inner sep=1.5pt] at (h15) {$\hat p_{1,5}$};
  \node[below left]  at ($(h23)+(0.05,0)$) {$\hat p_{2,3}$};
  \node[below right] at ($(h25)+(-0.05,0)$) {$\hat p_{2,5}$};
\end{tikzpicture}
\caption{The graph $G_8$ (left) and the phantom of a framework $G_8(p)$
(right). The picture of the phantom is schematic:
the two copies $p_{i,L}$ and $p_{i,R}$ of $p_i$, which are placed at the same
point, are drawn apart. The added vertices are white.}
\label{fig:eight-graph}
\end{figure}

\begin{figure}[ht]
\centering
\begin{tikzpicture}[scale=0.62, every node/.style={font=\small}]
  \foreach \k/\shift in {1/0,2/9.4} {
    \begin{scope}[xshift=\shift cm]
      \eightcoords{0.2}
      \begin{scope}[line width=0.4pt] \eightphantomedges{0.2} \end{scope}
      \ifnum\k=1
        \draw[line width=1.7pt, line join=round] (h13)--(1L)--(v4)--(v7)--(v3)--cycle;
      \else
        \draw[line width=1.7pt, line join=round] (h13)--(1R)--(v6)--(v8)--(v7)--(v3)--cycle;
      \fi
      \eightphantomvertices{1.7pt}
      \node[below right, inner sep=1.5pt, font=\scriptsize] at (h13) {$\hat p_{1,3}$};
      \node[above left, font=\scriptsize]  at (1L) {$p_{1,L}$};
      \node[above right, font=\scriptsize] at (1R) {$p_{1,R}$};
      \node at (0,-4.3) {$C_\k$};
    \end{scope}
  }
\end{tikzpicture}
\caption{The cycles $C_1$ and $C_2$ in the phantom of $G_8(p)$.}
\label{fig:eight-cycles}
\end{figure}
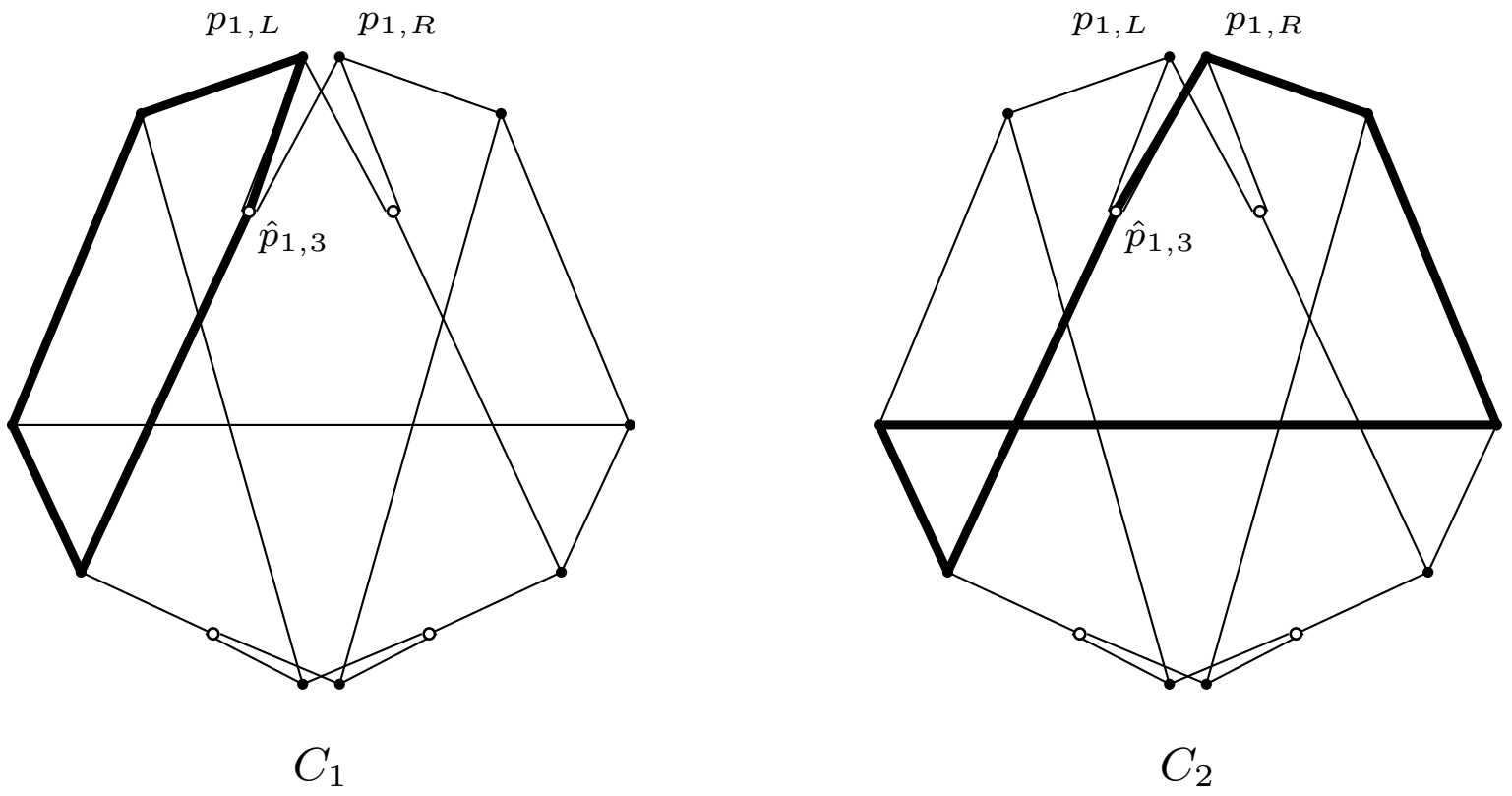

Consider the two
cycles
\[
\begin{array}{l|l|l|l}
 & \text{vertices of the cycle} & \text{frame points of } C_k' & X(C_k)\\\hline
C_1 & \hat p_{1,3},\ p_{1,L},\ p_4,\ p_7,\ p_3 & p_5,\ p_2,\ p_8,\ p_2 & x_{1,3}\\
C_2 & \hat p_{1,3},\ p_{1,R},\ p_6,\ p_8,\ p_7,\ p_3 & p_5,\ p_2,\ p_5,\ p_4,\ p_2 & 1-x_{1,3}
\end{array}
\]
They are shown in Figure~\ref{fig:eight-cycles}. Both pass through $\hat p_{1,3}$ from its outer edge, $C_1$ to the left and
$C_2$ to the right edge. The reduced cycles are the quadrilateral $p_1p_4p_7p_3$ and the pentagon
$p_1p_6p_8p_7p_3$. Let us explain the frame points of $C_1'$. The third edge
at $p_{1,L}$ leads to $\hat p_{1,5}$, and the third edge at $p_3$ leads to
$\hat p_{2,3}$; by Remark~\ref{rem:frame-on-line} we replace these frame
points by $p_5$ and $p_2$. The third edge at $p_4$ leads to $p_{2,L}$, which
is placed at $p_2$, and the third edge at $p_7$ leads to $p_8$. The frame
points of $C_2'$ are found in the same way.
The Ceva coefficients of the reduced cycles are
\[
  M_1=\frac{[\,1\,4\,2\,]\,[\,4\,7\,8\,]\,[\,7\,3\,2\,]\,[\,3\,1\,5\,]}
           {[\,1\,4\,5\,]\,[\,4\,7\,2\,]\,[\,7\,3\,8\,]\,[\,3\,1\,2\,]},
  \qquad
  M_2=\frac{[\,1\,6\,2\,]\,[\,6\,8\,5\,]\,[\,8\,7\,4\,]\,[\,7\,3\,2\,]\,[\,3\,1\,5\,]}
           {[\,1\,6\,5\,]\,[\,6\,8\,2\,]\,[\,8\,7\,5\,]\,[\,7\,3\,4\,]\,[\,3\,1\,2\,]}.
\]

All these brackets are non-zero, since each of them consists of a vertex and
two of its neighbours. The equations~\eqref{eq:system} for $C_1$ and $C_2$ are
\begin{equation}\label{eq:eight-system}
  \frac{1}{x_{1,3}}=M_1,\qquad \frac{1}{1-x_{1,3}}=M_2 .
\end{equation}

\begin{proposition}\label{prop:eight}
Let $G_8(p)$ be a framework in the plane on the graph $G_8$ such that every
vertex has non-hypercollinear edges. Then $G_8(p)$ has a self-stress that is
non-zero on all edges if and only if
\begin{equation}\label{eq:eight-condition}
  \frac{1}{M_1}+\frac{1}{M_2}=1 .
\end{equation}
In this case the space of self-stresses is one-dimensional, and
$x_{1,3}=1/M_1$.
\end{proposition}

\begin{proof}
Let $s$ be a self-stress that is non-zero on all edges. First we show that
$\Phi(s)$ is non-zero on all edges of the phantom. By
Definition~\ref{def:phantomstress} we have to check that $a_k\neq 0$ and
$a_k\neq s_{i,j_k}$ at the vertices $p_1$ and $p_2$. Let $i\in\{1,2\}$, and
recall that $C(p_i)=(p_3,p_5)$, $L(p_i)=\{p_4\}$ and $R(p_i)=\{p_6\}$. If
$a_1=0$, then~\eqref{eq:split} reads
$s_{i,4}(p_4-p_i)+a_2(p_5-p_i)=0$. Since $s_{i,4}\neq 0$, the points $p_i$,
$p_4$, $p_5$ are on one line, which contradicts our assumption. In the same
way $a_2\neq 0$. The equilibrium condition at $p_{i,R}$ is
$s_{i,6}(p_6-p_i)+(s_{i,3}-a_1)(p_3-p_i)+(s_{i,5}-a_2)(p_5-p_i)=0$, and the
same argument gives $a_1\neq s_{i,3}$ and $a_2\neq s_{i,5}$. Now
Theorem~\ref{thm:system}(i) applies to the cycles $C_1$ and $C_2$ and
gives~\eqref{eq:eight-system}. Adding the inverses of the two equations we
get~\eqref{eq:eight-condition}.
\vspace{2mm}

Conversely, let~\eqref{eq:eight-condition} hold, and set $x_{1,3}=1/M_1$. Then
$x_{1,3}\neq 0$ and $1-x_{1,3}=1/M_2\neq 0$, and~\eqref{eq:eight-system} holds.
Let $H$ be the graph obtained from the graph of the phantom by replacing each
of the added vertices $\hat p_{1,5}$, $\hat p_{2,3}$, $\hat p_{2,5}$ by three
vertices of degree $1$, one for each of its edges. It has $21$ edges and $20$
vertices. The cycles $C_1$, $C_2$ are cycles of $H$, and removing the edges
$p_{1,L}\,p_4\in C_1$ and $p_{1,R}\,p_6\in C_2$ leaves a spanning tree of $H$.
So $C_1$, $C_2$ form a basis of the cycle space of $H$. For the $11$ vertices
of degree $3$ of $H$ we define the functions $c_u$ as in the proof of
Theorem~\ref{thm:system}(ii), using $x_{1,3}$ at $\hat p_{1,3}$, and we let
$c_u=1$ at the vertices of degree $1$. By~\eqref{eq:eight-system} and
Lemma~\ref{lem:gluing} there is a function $\sigma$ on the $21$ edges, with
non-zero values and unique up to a scalar factor, which satisfies the
equilibrium conditions at all vertices of the phantom except, possibly, at
$\hat p_{1,5}$, $\hat p_{2,3}$, $\hat p_{2,5}$. Let $g_1$, $g_2$, $g_3$ be the
sums of the forces of $\sigma$ at these vertices; they are parallel to the
lines $p_1p_5$, $p_2p_3$, $p_2p_5$. The sum of all forces of a stress and the
sum of their moments are zero. The forces $g_2$ and $g_3$ act along lines
through $p_2$, so the moment of $g_1$ with respect to $p_2$ is zero. The line
$p_1p_5$ does not pass through $p_2$, because $p_5$ has non-hypercollinear
edges; hence $g_1=0$. Then $g_2+g_3=0$, and $g_2=g_3=0$, because the lines
$p_2p_3$ and $p_2p_5$ are different. So $\sigma$ is a self-stress of the
phantom, and by Theorem~\ref{thm:phantom-isomorphism} it is $\Phi(s)$ for a
self-stress $s$ of $G_8(p)$ that is non-zero on all edges.
\vspace{2mm}

Every self-stress that is non-zero on all edges has $x_{1,3}=1/M_1$, so it is
proportional to $s$ by the uniqueness of $\sigma$. If $s'$ is any self-stress,
then $s'+ts$ is non-zero on all edges for all but finitely many $t$; hence
$s'$ is proportional to $s$.
\end{proof}

\begin{remark}\label{rem:eight-pure}
Under the assumption of Proposition~\ref{prop:eight}, every non-zero
self-stress of $G_8(p)$ is non-zero on all edges. Indeed, at a vertex of
degree $3$ with non-hypercollinear edges a self-stress that vanishes on one
edge vanishes on all three; every edge of $G_8$ has an endpoint of degree
$3$, and the vertices of degree $3$ form a connected subgraph. So
condition~\eqref{eq:eight-condition} is equivalent to the existence of a
non-zero self-stress, as is the pure condition of $G_8$. In fact, the two
conditions seem to coincide: exact computations at $144$ random rational
configurations give the identity
\[
  \frac{1}{M_1}+\frac{1}{M_2}-1
  =\pm\frac{\det R_0(p)}{(y_2-y_1)\,
     [\,1\,4\,2\,]\,[\,1\,6\,2\,]\,[\,6\,8\,5\,]\,[\,8\,7\,4\,]\,[\,7\,3\,2\,]\,[\,3\,1\,5\,]},
\]
where $y_i$ is the second coordinate of $p_i$, the matrix $R_0(p)$ is
obtained from the rigidity matrix of $G_8(p)$ by deleting the two columns of
$p_1$ and the first column of $p_2$, and the sign depends on the order of the
rows. We do not prove this identity here. The quotient
$\det R_0(p)/(y_2-y_1)$ is, up to sign, the pure condition of $G_8$, which has
six brackets in each term. So no additional factor occurs here, in contrast to
the factor $\Lambda(p)$ of Remark~\ref{rem:ten-lines}.
\end{remark}

In the next example we consider a particular configuration of $G_8$, check
the criterion of Proposition~\ref{prop:eight} for it, and write down the
corresponding self-stress.

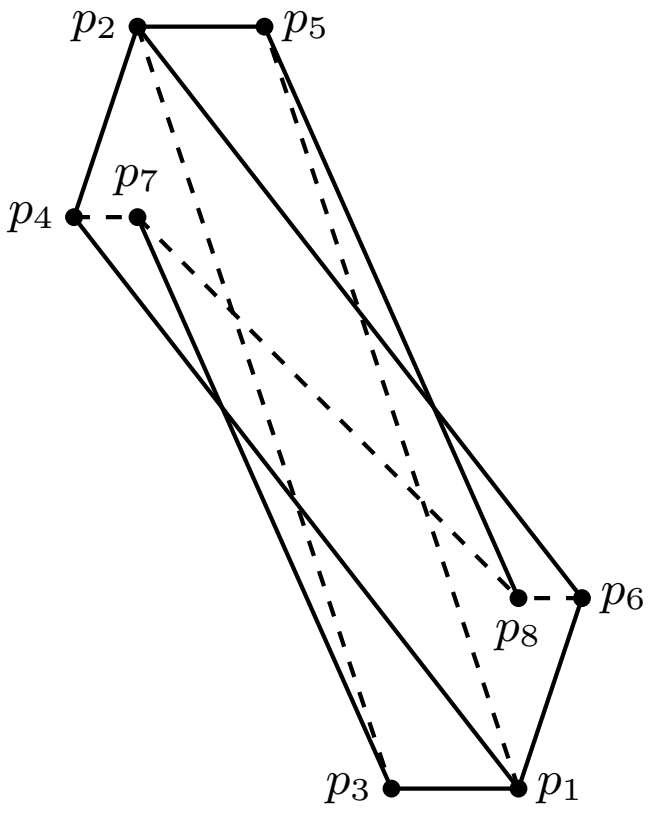
\begin{figure}[ht]
\centering
\begin{tikzpicture}[scale=0.42, every node/.style={font=\small}]
  \coordinate (1) at (3,-6);  \coordinate (2) at (-3,6);
  \coordinate (3) at (1,-6);  \coordinate (5) at (-1,6);
  \coordinate (4) at (-4,3);  \coordinate (6) at (4,-3);
  \coordinate (7) at (-3,3);  \coordinate (8) at (3,-3);
  \foreach \a/\b in {1/3,1/4,1/6,2/5,2/6,2/4,3/7,5/8} \draw[thick] (\a)--(\b);
  \foreach \a/\b in {1/5,2/3,4/7,6/8,7/8} \draw[thick,dashed] (\a)--(\b);
  \foreach \v in {1,...,8} \fill (\v) circle (4pt);
  \node[right] at (1) {$p_1$}; \node[left] at (2) {$p_2$};
  \node[left]  at (3) {$p_3$}; \node[right] at (5) {$p_5$};
  \node[left]  at (4) {$p_4$}; \node[right] at (6) {$p_6$};
  \node[above, inner sep=4pt] at (7) {$p_7$}; \node[below, inner sep=4pt] at (8) {$p_8$};
\end{tikzpicture}
\caption{The framework $G_8(p)$ of Example~\ref{ex:eight}. The stress is
negative on the five dashed edges and positive on the other edges.}
\label{fig:eight}
\end{figure}

\begin{example}\label{ex:eight}
Consider the framework $G_8(p)$ with
\[
  p_1=(3,-6),\ p_3=(1,-6),\ p_4=(-4,3),\ p_7=(-3,3),\qquad
  p_2=-p_1,\ p_5=-p_3,\ p_6=-p_4,\ p_8=-p_7,
\]
see Figure~\ref{fig:eight}. Then
\[
  M_1=\frac{(-30)\cdot(-6)\cdot 12\cdot 24}{(-48)\cdot 3\cdot 30\cdot 24}=-\frac12,
  \qquad
  M_2=\frac{30\cdot(-9)\cdot 6\cdot 12\cdot 24}{24\cdot(-9)\cdot(-30)\cdot(-9)\cdot 24}=\frac13,
\]
so $1/M_1+1/M_2=-2+3=1$, and $x_{1,3}=-2$. Indeed,
\[
\begin{array}{llllll}
 s_{1,3}=2, & s_{1,4}=2, & s_{1,5}=-3, & s_{1,6}=6, & s_{3,7}=4, & s_{4,7}=-20,\\
 s_{2,5}=2, & s_{2,6}=2, & s_{2,3}=-3, & s_{2,4}=6, & s_{5,8}=4, & s_{6,8}=-20,
\end{array}
 \qquad s_{7,8}=-6
\]
is a self-stress of $G_8(p)$. By Definition~\ref{def:phantomstress}, its
phantom variables at $p_1$ are determined by
\[
  2\,(-7,9)+(-2)\cdot 2\,(-2,0)+\tfrac12\cdot(-3)\,(-4,12)=(0,0),
\]
so that $x_{1,3}=-2$ and $x_{1,5}=\tfrac12$.
\end{example}

\section{A second example: a framework on ten vertices}\label{sec:ten}

In this section we apply Theorem~\ref{thm:system} to the graph $G$ shown in
Figure~\ref{fig:ten} on the left; this is the graph considered at the end
of~\cite{Karpenkov2021}. It has ten vertices $v_1,\ldots,v_{10}$ and
$17=2\cdot 10-3$ edges:
\begin{itemize}
\item the edges $v_iv_{i+1}$ for $i=1,\ldots,8$ (indices modulo $8$);
\item the edges $v_1v_6$, $v_3v_8$, $v_5v_2$, $v_7v_4$;
\item the edges $v_{10}v_2$, $v_{10}v_4$, $v_{10}v_9$, $v_9v_6$, $v_9v_8$.
\end{itemize}
The vertices $v_2$, $v_4$, $v_6$, $v_8$ have degree $4$, and the other six
vertices have degree $3$. The graph $G$ is generically isostatic in the plane: it has $2\cdot 10-3$
edges, and its rigidity matrix has rank $17$ for the framework with
\[
\begin{array}{lllll}
 p_1=(4,0), & p_2=(7,1), & p_3=(8,3), & p_4=(7,5), & p_5=(4,6),\\
 p_6=(1,5), & p_7=(0,3), & p_8=(1,1), & p_9=(3,3), & p_{10}=(5,3),
\end{array}
\]
which is the framework of Figure~\ref{fig:ten} on the left. So the pure condition of~\cite{WhiteWhiteley1983} is defined for $G$. Every cycle of $G$ passes through at least two
vertices of degree $4$. For this reason the technique
of~\cite{Karpenkov2021}, which gives explicit conditions for all graphs with
$m\le 9$ vertices and $2m-3$ edges, does not work for $G$ (see the Introduction for recent results on the pure
condition of this graph). Note that $G$ has
a symmetry $\tau$ of order two:
\[
  \tau(v_i)=v_{i+4}\quad(i=1,\ldots,8,\ \text{indices modulo } 8),\qquad
  \tau(v_9)=v_{10},\qquad\tau(v_{10})=v_9 .
\]

\newcommand{\tencoords}[1]{%
  \foreach \k/\x/\y in {1/4/0,2/7/1,3/8/3,4/7/5,5/4/6,6/1/5,7/0/3,8/1/1,9/3/3,10/5/3}
    \coordinate (v\k) at (\x,\y);
  \foreach \i/\ang in {2/37.98,4/120.47,6/217.98,8/300.47} {
    \coordinate (\i L) at ($(v\i)+(\ang:#1)$);
    \coordinate (\i R) at ($(v\i)+(\ang+180:#1)$);
  }
  \foreach \i/\a/\b/\t in {2/10/5/0.37,4/10/7/0.20,6/9/1/0.37,8/9/3/0.20} {
    \coordinate (h\i-\a) at ($(v\i)!0.42!(v\a)$);
    \coordinate (h\i-\b) at ($(v\i)!\t!(v\b)$);
  }
}
\newcommand{\tenphantomedges}[1]{%
  \foreach \i/\ang/\a/\b/\l/\r in {2/37.98/10/5/3/1,4/120.47/10/7/5/3,6/217.98/9/1/7/5,8/300.47/9/3/1/7} {
    \draw (\i L)--(v\l); \draw (\i R)--(v\r);
    \foreach \j in {\a,\b} {
      \draw (\i L)--($(h\i-\j)+(\ang:0.4*#1)$);
      \draw (\i R)--($(h\i-\j)+(\ang+180:0.4*#1)$);
      \draw (h\i-\j)--(v\j);
    }
  }
  \draw (v9)--(v10);
}
\newcommand{\tenphantomvertices}[1]{%
  \foreach \v in {v1,v3,v5,v7,v9,v10,2L,2R,4L,4R,6L,6R,8L,8R} \fill (\v) circle (#1);
  \foreach \v in {h2-10,h2-5,h4-10,h4-7,h6-9,h6-1,h8-9,h8-3}
    \draw[fill=white,line width=0.5pt] (\v) circle (#1);
}

\begin{figure}[t]
\centering
\begin{tikzpicture}[scale=0.6, baseline=(current bounding box.center), line width=0.75pt, every node/.style={font=\small}]
  \tencoords{0}
  \draw (v1)--(v2)--(v3)--(v4)--(v5)--(v6)--(v7)--(v8)--cycle;
  \foreach \a/\b in {1/6,3/8,5/2,7/4,10/2,10/4,10/9,9/6,9/8} \draw (v\a)--(v\b);
  \foreach \k in {1,...,10} \fill (v\k) circle (3pt);
  \node[below] at (v1) {$v_1$}; \node[above] at (v5) {$v_5$};
  \node[right] at (v3) {$v_3$}; \node[left]  at (v7) {$v_7$};
  \node[below right, inner sep=2pt] at (v2) {$v_2$};
  \node[above right, inner sep=2pt] at (v4) {$v_4$};
  \node[above left, inner sep=2pt]  at (v6) {$v_6$};
  \node[below left, inner sep=2pt]  at (v8) {$v_8$};
  \node[above] at ($(v9)+(1pt,0)$) {$v_9$};
  \node[below] at ($(v10)+(-1pt,0)$) {$v_{10}$};
\end{tikzpicture}%
\quad
\begin{tikzpicture}[scale=1.12, baseline=(current bounding box.center), line width=0.75pt, every node/.style={font=\small}]
  \tencoords{0.1027}
  \tenphantomedges{0.1027}
  \tenphantomvertices{1.6pt}
  \node[below] at (v1) {$p_1$}; \node[above] at (v5) {$p_5$};
  \node[right] at (v3) {$p_3$}; \node[left]  at (v7) {$p_7$};
  \node[above] at ($(v9)+(2pt,0)$) {$p_9$};
  \node[below] at ($(v10)+(-2pt,0)$) {$p_{10}$};
  \node[right] at (2L) {$p_{2,L}$}; \node[below] at (2R) {$p_{2,R}$};
  \node[above] at (4L) {$p_{4,L}$}; \node[right] at (4R) {$p_{4,R}$};
  \node[left]  at (6L) {$p_{6,L}$}; \node[above] at (6R) {$p_{6,R}$};
  \node[below] at (8L) {$p_{8,L}$}; \node[left]  at (8R) {$p_{8,R}$};
  \node[below left, inner sep=1.5pt]  at (h2-10) {$\hat p_{2,10}$};
  \node[above right, inner sep=1.5pt] at (h2-5)  {$\hat p_{2,5}$};
  \node[below right, inner sep=1.5pt] at (h4-10) {$\hat p_{4,10}$};
  \node[above] at (h4-7) {$\hat p_{4,7}$};
  \node[above right, inner sep=1.5pt] at (h6-9)  {$\hat p_{6,9}$};
  \node[below left, inner sep=1.5pt]  at (h6-1)  {$\hat p_{6,1}$};
  \node[above left, inner sep=1.5pt]  at (h8-9)  {$\hat p_{8,9}$};
  \node[below] at (h8-3) {$\hat p_{8,3}$};
\end{tikzpicture}
\caption{The graph $G$ (left) and the phantom of a framework $G(p)$
(right). The picture of the phantom is schematic: the two copies $p_{i,L}$
and $p_{i,R}$ of $p_i$, which are placed at the same point, are drawn apart.
The added vertices are white.}
\label{fig:ten}
\end{figure}
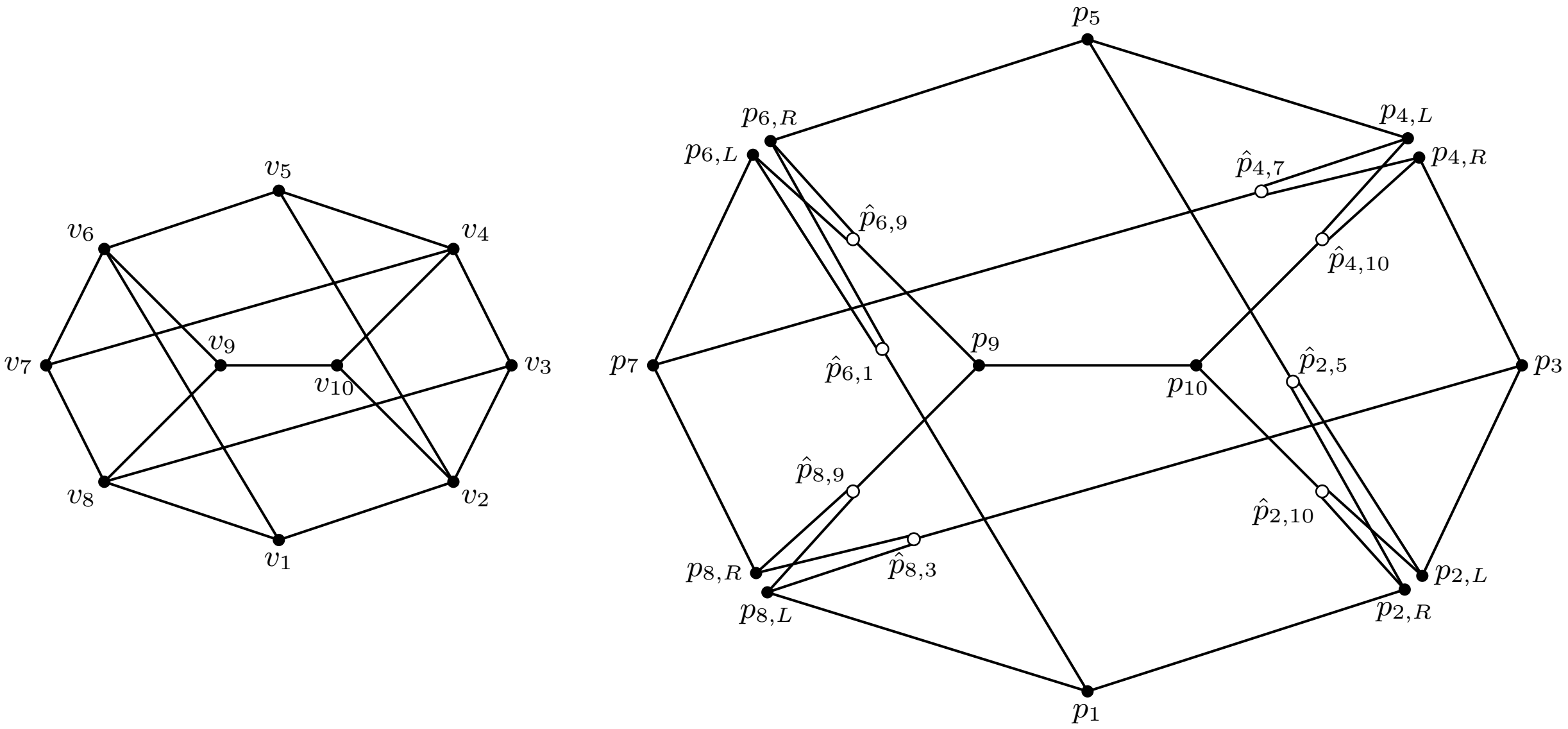

Throughout this section $G(p)$ is a framework in the plane on the graph $G$
such that every vertex has non-hypercollinear edges, that is, the points
$p_i$, $p_j$, $p_k$ are not on one line whenever $v_iv_j$ and $v_iv_k$ are
edges of $G$. We write
\[
  [\,i\,j\,k\,]=[\,p_i\,p_j\,p_k\,]=\det(p_i-p_k,\,p_j-p_k).
\]

\subsection{The phantom}

The vertices of degree at least $n+2=4$ are $p_2$, $p_4$, $p_6$ and $p_8$.
We perform elementary phantomisations at these four vertices with respect to
the following data (the numbers $\lambda_k\in(0,1)$ are arbitrary):
\begin{equation}\label{eq:ten-phantom}
\begin{array}{c|c|c|c}
  p_i & C(p_i) & L(p_i) & R(p_i)\\ \hline
  p_2 & (p_{10},\,p_5) & \{p_3\} & \{p_1\}\\
  p_4 & (p_{10},\,p_7) & \{p_5\} & \{p_3\}\\
  p_6 & (p_{9},\,p_1) & \{p_7\} & \{p_5\}\\
  p_8 & (p_{9},\,p_3) & \{p_1\} & \{p_7\}
\end{array}
\end{equation}
The resulting framework $\Phi(G(p))$ is a phantom of $G(p)$; it is shown in
Figure~\ref{fig:ten} on the right, and it is invariant under $\tau$. It has
$22$ vertices, all of degree $3$, and $33$ edges:
\begin{itemize}
\item the six vertices $p_1$, $p_3$, $p_5$, $p_7$, $p_9$, $p_{10}$;
\item the eight copies $p_{i,L}$, $p_{i,R}$ for $i=2,4,6,8$;
\item the eight added vertices $\hat p_{2,10}$, $\hat p_{2,5}$,
  $\hat p_{4,10}$, $\hat p_{4,7}$, $\hat p_{6,9}$, $\hat p_{6,1}$,
  $\hat p_{8,9}$, $\hat p_{8,3}$.
\end{itemize}
Let $s$ be a self-stress of $G(p)$ that is non-zero on all edges. We denote
by $x_{i,j}$ the phantom variable of $\Phi(s)$ at $\hat p_{i,j}$. By
Definition~\ref{def:phantomstress}, the variables at $p_2$ are determined by
\begin{equation}\label{eq:ten-x}
  s_{2,3}\,(p_3-p_2)+x_{2,10}\,s_{2,10}\,(p_{10}-p_2)
  +x_{2,5}\,s_{2,5}\,(p_5-p_2)=0 ,
\end{equation}
and similarly at $p_4$, $p_6$ and $p_8$. So we have eight variables
$x_{2,10}$, $x_{2,5}$, $x_{4,10}$, $x_{4,7}$, $x_{6,9}$, $x_{6,1}$,
$x_{8,9}$, $x_{8,3}$.

\subsection{Six cycles and their equations}

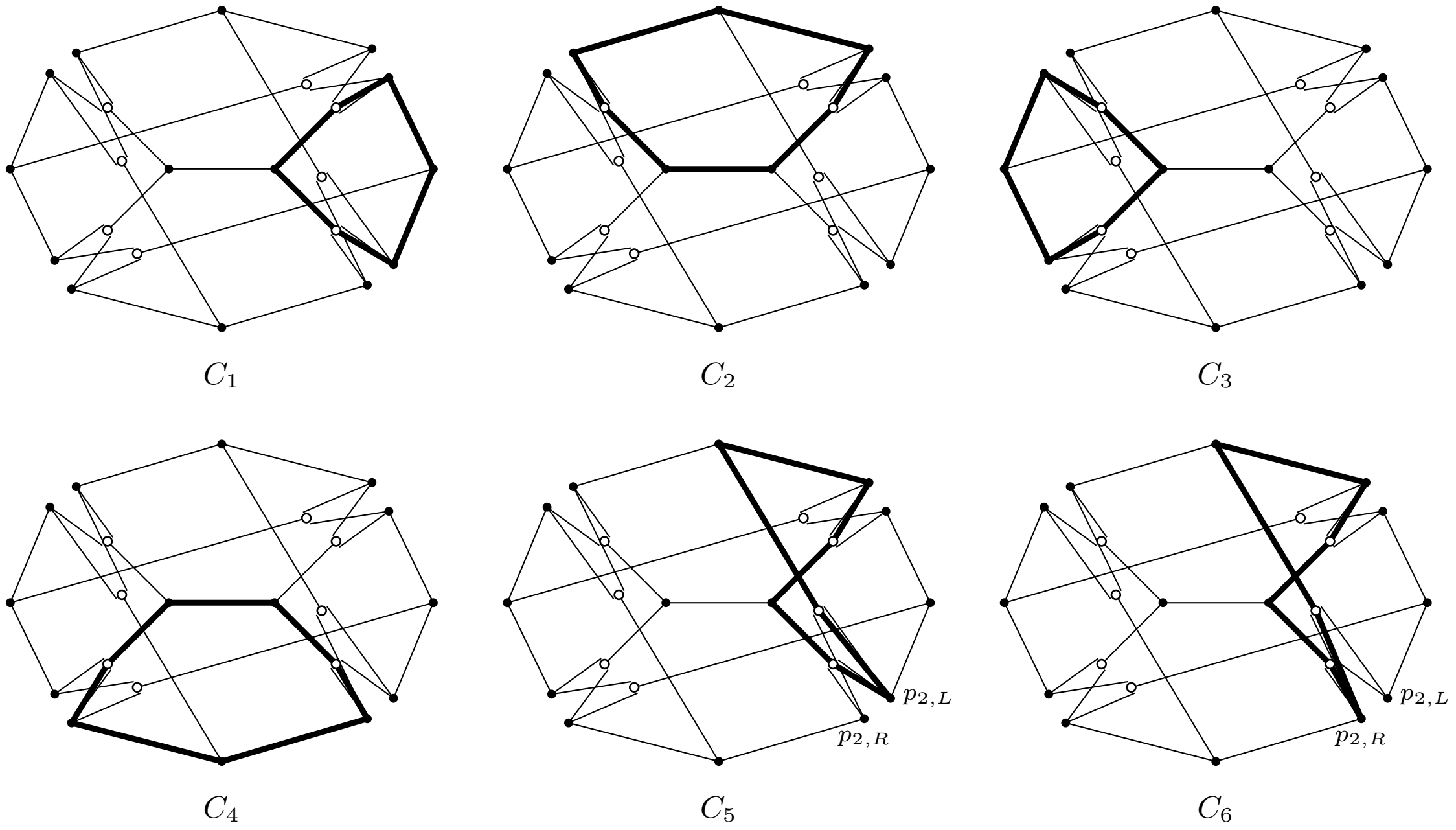
\begin{figure}[t]
\centering
\begin{tikzpicture}[scale=0.54, every node/.style={font=\small}]
  \foreach \k/\sx/\sy/\cyc in {
      1/0/0/{(v10)--(h2-10)--(2L)--(v3)--(4R)--(h4-10)},
      2/9.4/0/{(v10)--(h4-10)--(4L)--(v5)--(6R)--(h6-9)--(v9)},
      3/18.8/0/{(v9)--(h6-9)--(6L)--(v7)--(8R)--(h8-9)},
      4/0/-8.2/{(v9)--(h8-9)--(8L)--(v1)--(2R)--(h2-10)--(v10)},
      5/9.4/-8.2/{(v5)--(h2-5)--(2L)--(h2-10)--(v10)--(h4-10)--(4L)},
      6/18.8/-8.2/{(v5)--(h2-5)--(2R)--(h2-10)--(v10)--(h4-10)--(4L)}} {
    \begin{scope}[shift={(\sx,\sy)}]
      \tencoords{0.3148}
      \begin{scope}[line width=0.4pt] \tenphantomedges{0.3148} \end{scope}
      \draw[line width=1.7pt, line join=round] \cyc--cycle;
      \tenphantomvertices{2.4pt}
      \ifnum\k>4
        \node[right, font=\scriptsize] at (2L) {$p_{2,L}$};
        \node[below, font=\scriptsize] at (2R) {$p_{2,R}$};
      \fi
      \node at (4,-0.9) {$C_\k$};
    \end{scope}
  }
\end{tikzpicture}
\caption{The cycles $C_1,\ldots,C_6$ in the phantom of $G(p)$. The cycles $C_5$
and $C_6$ differ only at $p_2$: the cycle $C_5$ passes through the copy
$p_{2,L}$, and $C_6$ through the copy $p_{2,R}$.}
\label{fig:ten-cycles}
\end{figure}

Consider the six cycles $C_1,\ldots,C_6$ of the phantom shown in
Figure~\ref{fig:ten-cycles}. None of them turns at added vertices. In the
following table we list the vertices of each cycle, the frame points of its
reduced cycle $C_k'$ at the regular vertices (in the order of these
vertices), and its combinatorial coefficient.
\begin{equation}\label{eq:ten-cycles}
\renewcommand{\arraystretch}{1.3}
\begin{array}{c|l|l|l}
   & \text{vertices of the cycle} & \text{frame points of } C_k' & X(C_k)\\ \hline
  C_1 & p_{10},\ \hat p_{2,10},\ p_{2,L},\ p_3,\ p_{4,R},\ \hat p_{4,10}
      & p_9,\ p_5,\ p_8,\ p_7
      & x_{2,10}\,/\,(1-x_{4,10})\\
  C_2 & p_{10},\ \hat p_{4,10},\ p_{4,L},\ p_5,\ p_{6,R},\ \hat p_{6,9},\ p_9
      & p_2,\ p_7,\ p_2,\ p_1,\ p_8
      & x_{4,10}\,/\,(1-x_{6,9})\\
  C_3 & p_{9},\ \hat p_{6,9},\ p_{6,L},\ p_7,\ p_{8,R},\ \hat p_{8,9}
      & p_{10},\ p_1,\ p_4,\ p_3
      & x_{6,9}\,/\,(1-x_{8,9})\\
  C_4 & p_{9},\ \hat p_{8,9},\ p_{8,L},\ p_1,\ p_{2,R},\ \hat p_{2,10},\ p_{10}
      & p_6,\ p_3,\ p_6,\ p_5,\ p_4
      & x_{8,9}\,/\,(1-x_{2,10})\\
  C_5 & p_5,\ \hat p_{2,5},\ p_{2,L},\ \hat p_{2,10},\ p_{10},\ \hat p_{4,10},\ p_{4,L}
      & p_6,\ p_3,\ p_9,\ p_7
      & x_{2,5}\,x_{4,10}\,/\,x_{2,10}\\
  C_6 & p_5,\ \hat p_{2,5},\ p_{2,R},\ \hat p_{2,10},\ p_{10},\ \hat p_{4,10},\ p_{4,L}
      & p_6,\ p_1,\ p_9,\ p_7
      & (1-x_{2,5})\,x_{4,10}\,/\,(1-x_{2,10})
\end{array}
\end{equation}
Let us explain the first line. The regular vertices of $C_1$ are $p_{10}$,
$p_{2,L}$, $p_3$ and $p_{4,R}$, so the reduced cycle $C_1'$ has the vertices
$p_{10}$, $p_2$, $p_3$, $p_4$. The third edges at these vertices lead to
$p_9$, $\hat p_{2,5}$, $\hat p_{8,3}$ and $\hat p_{4,7}$. By
Remark~\ref{rem:frame-on-line} we replace the last three frame points by
$p_5$, $p_8$ and $p_7$. The cycle $C_1$ passes through $\hat p_{2,10}$ from
the outer edge to the left edge, and through $\hat p_{4,10}$ from the right
edge to the outer edge; so $t_{\hat p_{2,10}}(C_1)=x_{2,10}$ and
$t_{\hat p_{4,10}}(C_1)=1/(1-x_{4,10})$. The other lines are obtained in the
same way. Note that $C_3=\tau(C_1)$ and $C_4=\tau(C_2)$, and that $C_5$ and
$C_6$ differ only in the copy of $p_2$ through which they pass.

The Ceva coefficients $M_k=M(C_k')$ of the reduced cycles are
\begin{equation}\label{eq:ten-M}
\begin{aligned}
  M_1&=\frac{[\,10\;2\;5\,]\,[\,2\;3\;8\,]\,[\,3\;4\;7\,]\,[\,4\;10\;9\,]}
            {[\,10\;2\;9\,]\,[\,2\;3\;5\,]\,[\,3\;4\;8\,]\,[\,4\;10\;7\,]},
  &
  M_2&=\frac{[\,10\;4\;7\,]\,[\,4\;5\;2\,]\,[\,5\;6\;1\,]\,[\,6\;9\;8\,]\,[\,9\;10\;2\,]}
            {[\,10\;4\;2\,]\,[\,4\;5\;7\,]\,[\,5\;6\;2\,]\,[\,6\;9\;1\,]\,[\,9\;10\;8\,]},
  \\[4pt]
  M_3&=\frac{[\,9\;6\;1\,]\,[\,6\;7\;4\,]\,[\,7\;8\;3\,]\,[\,8\;9\;10\,]}
            {[\,9\;6\;10\,]\,[\,6\;7\;1\,]\,[\,7\;8\;4\,]\,[\,8\;9\;3\,]},
  &
  M_4&=\frac{[\,9\;8\;3\,]\,[\,8\;1\;6\,]\,[\,1\;2\;5\,]\,[\,2\;10\;4\,]\,[\,10\;9\;6\,]}
            {[\,9\;8\;6\,]\,[\,8\;1\;3\,]\,[\,1\;2\;6\,]\,[\,2\;10\;5\,]\,[\,10\;9\;4\,]},
  \\[4pt]
  M_5&=\frac{[\,5\;2\;3\,]\,[\,2\;10\;9\,]\,[\,10\;4\;7\,]\,[\,4\;5\;6\,]}
            {[\,5\;2\;6\,]\,[\,2\;10\;3\,]\,[\,10\;4\;9\,]\,[\,4\;5\;7\,]},
  &
  M_6&=\frac{[\,5\;2\;1\,]\,[\,2\;10\;9\,]\,[\,10\;4\;7\,]\,[\,4\;5\;6\,]}
            {[\,5\;2\;6\,]\,[\,2\;10\;1\,]\,[\,10\;4\;9\,]\,[\,4\;5\;7\,]}.
\end{aligned}
\end{equation}
All these brackets are non-zero, because every vertex of $G(p)$ has
non-hypercollinear edges. The equations~\eqref{eq:system} for the cycles
$C_1,\ldots,C_6$, written as in Remark~\ref{rem:splitting}, are
\begin{equation}\label{eq:ten-system}
\begin{gathered}
  \frac{1-x_{4,10}}{x_{2,10}}=M_1, \qquad
  \frac{1-x_{6,9}}{x_{4,10}}=M_2, \qquad
  \frac{1-x_{8,9}}{x_{6,9}}=M_3, \qquad
  \frac{1-x_{2,10}}{x_{8,9}}=M_4, \\[6pt]
  \frac{x_{2,10}}{x_{2,5}\,x_{4,10}}=M_5, \qquad
  \frac{1-x_{2,10}}{(1-x_{2,5})\,x_{4,10}}=M_6 .
\end{gathered}
\end{equation}
This is a system of six equations in the five variables $x_{2,10}$,
$x_{4,10}$, $x_{6,9}$, $x_{8,9}$ and $x_{2,5}$. Its left-hand sides are
determined by the graph of the phantom and by the cycles, and its
right-hand sides are projective invariants of the ten points.

\subsection{The condition}

Let us eliminate the variables from~\eqref{eq:ten-system}. The first four
equations form a linear system
\begin{equation}\label{eq:ten-linear}
  M_1x_{2,10}+x_{4,10}=1,\qquad
  M_2x_{4,10}+x_{6,9}=1,\qquad
  M_3x_{6,9}+x_{8,9}=1,\qquad
  M_4x_{8,9}+x_{2,10}=1
\end{equation}
with determinant $M_1M_2M_3M_4-1$. Substituting these equations
consecutively into each other we get
\[
  x_{2,10}=1-M_4x_{8,9}=1-M_4+M_3M_4x_{6,9}=\cdots
  =1-M_4+M_3M_4-M_2M_3M_4+M_1M_2M_3M_4\,x_{2,10},
\]
and similarly for the other three variables. Hence
\begin{equation}\label{eq:ten-solution}
\begin{aligned}
  (1-M_1M_2M_3M_4)\,x_{2,10}&=1-M_4+M_3M_4-M_2M_3M_4,\\
  (1-M_1M_2M_3M_4)\,x_{4,10}&=1-M_1+M_4M_1-M_3M_4M_1,\\
  (1-M_1M_2M_3M_4)\,x_{6,9}&=1-M_2+M_1M_2-M_4M_1M_2,\\
  (1-M_1M_2M_3M_4)\,x_{8,9}&=1-M_3+M_2M_3-M_1M_2M_3.
\end{aligned}
\end{equation}
The last two equations of~\eqref{eq:ten-system} give
$x_{2,5}=x_{2,10}/(M_5x_{4,10})$ and
$1-x_{2,5}=(1-x_{2,10})/(M_6x_{4,10})$. Adding them we get
\begin{equation}\label{eq:ten-last}
  M_5M_6\,x_{4,10}=M_6\,x_{2,10}+M_5\,(1-x_{2,10}).
\end{equation}
Finally we multiply~\eqref{eq:ten-last} by $1-M_1M_2M_3M_4$ and
use~\eqref{eq:ten-solution}. This gives the equation $F(p)=0$, where
\begin{equation}\label{eq:ten-F}
\begin{aligned}
  F(p)={}&M_5M_6\,(1-M_1+M_1M_4-M_1M_3M_4)
        -M_6\,(1-M_4+M_3M_4-M_2M_3M_4)\\
        &-M_4M_5\,(1-M_3+M_2M_3-M_1M_2M_3).
\end{aligned}
\end{equation}
Since $F$ is a polynomial in the Ceva coefficients $M_1,\ldots,M_6$, it is
a projective invariant of the ten points $p_1,\ldots,p_{10}$: not only the
equation $F(p)=0$, but the number $F(p)$ itself does not change under
projective transformations. The same is true for the numbers defined
by~\eqref{eq:ten-solution}, and all assumptions of Corollary~\ref{cor:ten}
below are projectively invariant as well.

\begin{proposition}\label{prop:ten}
Let $G(p)$ be a framework in the plane on the graph $G$ such that every
vertex has non-hypercollinear edges.
\begin{enumerate}
\item[(i)] Let $s$ be a self-stress of $G(p)$ that is non-zero on all
  edges. Then all its phantom variables $x_{i,j}$ are different from $0$
  and $1$, and they satisfy the system~\eqref{eq:ten-system}. In particular,
  $F(p)=0$.
\item[(ii)] Conversely, suppose that the lines $p_4p_7$, $p_6p_1$ and
  $p_8p_3$ are neither concurrent nor parallel, and that real numbers
  $x_{2,10}$, $x_{4,10}$, $x_{6,9}$, $x_{8,9}$, $x_{2,5}$, different from
  $0$ and $1$, satisfy the system~\eqref{eq:ten-system}. Then $G(p)$ has a
  self-stress that is non-zero on all edges and has these phantom
  variables. It is unique up to a scalar factor.
\item[(iii)] Suppose that $M_1M_2M_3M_4\neq 1$ and that the four numbers
  $x_{2,10}$, $x_{4,10}$, $x_{6,9}$, $x_{8,9}$ defined
  by~\eqref{eq:ten-solution} are different from $0$ and $1$. Then the
  system~\eqref{eq:ten-system} has a solution if and only if $F(p)=0$. The
  solution is unique, and $x_{2,5}=x_{2,10}/(M_5x_{4,10})$ is different from
  $0$ and $1$.
\end{enumerate}
\end{proposition}

\begin{corollary}\label{cor:ten}
Let $G(p)$ be a framework in the plane on the graph $G$ such that every
vertex has non-hypercollinear edges, the lines $p_4p_7$, $p_6p_1$ and
$p_8p_3$ are neither concurrent nor parallel, $M_1M_2M_3M_4\neq 1$, and the
four numbers defined by~\eqref{eq:ten-solution} are different from $0$ and
$1$. Then $G(p)$ has a self-stress that is non-zero on all edges if and only
if
\[
  F(p)=0 .
\]
In this case the space of self-stresses of $G(p)$ is one-dimensional.
\end{corollary}

\begin{proof}[Proof of Proposition~\ref{prop:ten}]
(i) First we show that $\Phi(s)$ is non-zero on all edges of the phantom.
By Definition~\ref{def:phantomstress} we have to check that $a_k\neq 0$ and
$a_k\neq s_{i,j_k}$ at each of the vertices $p_2$, $p_4$, $p_6$, $p_8$. Let
$p_i$ be one of them, with $C(p_i)=(p_{j_1},p_{j_2})$, $L(p_i)=\{p_l\}$ and
$R(p_i)=\{p_r\}$. If $a_1=0$, then~\eqref{eq:split} reads
$s_{i,l}(p_l-p_i)+a_2(p_{j_2}-p_i)=0$. Since $s_{i,l}\neq 0$, the points
$p_i$, $p_l$, $p_{j_2}$ are on one line, which contradicts our assumption.
In the same way $a_2\neq 0$. The equilibrium condition at $p_{i,R}$ is
$s_{i,r}(p_r-p_i)+\sum_k(s_{i,j_k}-a_k)(p_{j_k}-p_i)=0$, and the same
argument gives $a_k\neq s_{i,j_k}$. Now Theorem~\ref{thm:system}(i) applies
to the cycles $C_1,\ldots,C_6$ and gives~\eqref{eq:ten-system}. We have
derived~\eqref{eq:ten-solution}, \eqref{eq:ten-last} and $F(p)=0$
from~\eqref{eq:ten-system} without any division.

\medskip

(ii) Let $H$ be the graph obtained from the graph of the phantom by
replacing each of the added vertices $\hat p_{4,7}$, $\hat p_{6,1}$,
$\hat p_{8,3}$ by three vertices of degree $1$, one for each of its edges.
The graph $H$ has the same $33$ edges as the phantom and $28$ vertices:
$9$ vertices of degree $1$ and the remaining $19$ vertices of the phantom.
The cycles $C_1,\ldots,C_6$ do not pass through $\hat p_{4,7}$,
$\hat p_{6,1}$, $\hat p_{8,3}$, so they are cycles of $H$. Each of them
contains an edge that is not contained in the other five:
\[
  p_3p_{2,L}\in C_1,\quad p_5p_{6,R}\in C_2,\quad p_7p_{6,L}\in C_3,\quad
  p_1p_{8,L}\in C_4,\quad \hat p_{2,5}\,p_{2,L}\in C_5,\quad
  \hat p_{2,5}\,p_{2,R}\in C_6 .
\]
One checks directly that removing these six edges from $H$ leaves a
spanning tree of $H$; the cycles $C_1,\ldots,C_6$ are its fundamental
cycles. So $H$ is connected, and $C_1,\ldots,C_6$ form a basis of the cycle
space of $H$.
\vspace{2mm}

For the $19$ vertices $u$ of degree $3$ of $H$ we define the functions
$c_u$ as in the proof of Theorem~\ref{thm:system}(ii), using the numbers
$x_{2,10}$, $x_{4,10}$, $x_{6,9}$, $x_{8,9}$, $x_{2,5}$ at the five added
vertices of $H$; at a vertex of degree $1$ we let $c_u=1$. The
equivalence~\eqref{eq:mu-XM} involves only the vertices of the cycle, so it
holds for the cycles $C_k$ in $H$, and by assumption we have $\mu(C_k)=1$
for $k=1,\ldots,6$. So by
Lemma~\ref{lem:gluing} there is a function $\sigma$ on the $33$ edges, with
non-zero values and unique up to a scalar factor, whose restriction to
$E(u)$ is proportional to $c_u$ for each of the $19$ vertices. In other
words, $\sigma$ is a stress on $\Phi(G(p))$ that satisfies the equilibrium
conditions at all vertices except, possibly, at
\[
  P_1=\hat p_{4,7},\qquad P_2=\hat p_{6,1},\qquad P_3=\hat p_{8,3} .
\]
Let $g_k$ be the sum of the forces of $\sigma$ at $P_k$. It is parallel to
the line $\ell_k$ containing the three edges at $P_k$; here
$\ell_1=p_4p_7$, $\ell_2=p_6p_1$ and $\ell_3=p_8p_3$. For every stress on a
framework the sum of the forces at all vertices is zero, and the sum of
their moments is zero as well, since the two forces of an edge are opposite
and act along the same line. Hence
\[
  g_1+g_2+g_3=0\qquad\text{and}\qquad
  P_1\times g_1+P_2\times g_2+P_3\times g_3=0,
\]
where $a\times b=a_1b_2-a_2b_1$. Write $g_k=\gamma_kd_k$, where $d_k$ is a
direction vector of $\ell_k$. The line $\ell_k$ has the equation
$z\times d_k=P_k\times d_k$. Therefore the three vectors
$(d_k,\,P_k\times d_k)\in\mathbb{R}^3$ are linearly dependent only if the
lines $\ell_1$, $\ell_2$, $\ell_3$ are concurrent or parallel: these
vectors are homogeneous coordinates of the three lines, and three lines of
the projective plane have linearly dependent coordinates exactly when they
pass through one point, finite or infinite. By
assumption this is not the case, so $\gamma_1=\gamma_2=\gamma_3=0$. This
is the only place where the assumption on the three lines is used; a direct
computation shows that the determinant of the three vectors is, up to the
sign, the expression $\Lambda(p)$ of Remark~\ref{rem:ten-lines}. Thus
$\sigma$ is a self-stress of $\Phi(G(p))$, and by
Theorem~\ref{thm:phantom-isomorphism} we have $\sigma=\Phi(s)$ for a
self-stress $s$ of $G(p)$. It is non-zero on all edges and has the given
phantom variables. The uniqueness follows from the uniqueness of $\sigma$.

\medskip

(iii) Since the determinant of~\eqref{eq:ten-linear} is non-zero, the
first four equations of~\eqref{eq:ten-system} have the unique
solution~\eqref{eq:ten-solution}. The last two equations can be solved for
$x_{2,5}$ if and only if
$x_{2,10}/(M_5x_{4,10})+(1-x_{2,10})/(M_6x_{4,10})=1$. This
is~\eqref{eq:ten-last}, which by~\eqref{eq:ten-solution} is equivalent to
$F(p)=0$. Then $x_{2,5}=x_{2,10}/(M_5x_{4,10})\neq 0$ and
$1-x_{2,5}=(1-x_{2,10})/(M_6x_{4,10})\neq 0$.
\end{proof}

\begin{proof}[Proof of Corollary~\ref{cor:ten}]
If $G(p)$ has a self-stress that is non-zero on all edges, then $F(p)=0$ by
Proposition~\ref{prop:ten}(i). Conversely, if $F(p)=0$, then the
system~\eqref{eq:ten-system} has a solution with all variables different
from $0$ and $1$ by Proposition~\ref{prop:ten}(iii), and $G(p)$ has a
self-stress $s$ that is non-zero on all edges by
Proposition~\ref{prop:ten}(ii). Let $s'$ be another self-stress of $G(p)$.
For all but finitely many real numbers $t$ the self-stress $s'+ts$ is
non-zero on all edges. By Proposition~\ref{prop:ten}(i) and~(iii) it has the
same phantom variables as $s$, so by Proposition~\ref{prop:ten}(ii) it is
proportional to $s$. Hence $s'$ is proportional to $s$.
\end{proof}

In the next example we consider a particular configuration of $G$, check the
condition of Corollary~\ref{cor:ten} for it, and write down the
corresponding self-stress.

\begin{figure}[t]
\centering
\begin{tikzpicture}[scale=0.4, line width=0.75pt, every node/.style={font=\small}]
  \foreach \k/\x/\y in {1/8/1,2/14/3,3/17/6,4/14/9,5/8/13,6/2/11,7/-1/7,8/2/1,9/5/5,10/11/5}
    \coordinate (\k) at (\x,\y);
  \draw (1)--(2)--(3)--(4)--(5)--(6)--(7)--(8)--cycle;
  \foreach \a/\b in {10/2,10/4,10/9,9/6,9/8} \draw (\a)--(\b);
  \foreach \a/\b in {1/6,3/8,5/2,7/4} \draw[dash pattern=on 2.4pt off 2.4pt] (\a)--(\b);
  \foreach \k in {1,...,10} \fill (\k) circle (4.5pt);
  \node[below] at (1) {$p_1$}; \node[above] at (5) {$p_5$};
  \node[right] at (3) {$p_3$}; \node[left]  at (7) {$p_7$};
  \node[below right, inner sep=2pt] at (2) {$p_2$};
  \node[above right, inner sep=2pt] at (4) {$p_4$};
  \node[above left, inner sep=2pt]  at (6) {$p_6$};
  \node[below left, inner sep=2pt]  at (8) {$p_8$};
  \node[left] at ($(9)+(-1pt,0)$) {$p_9$};
  \node[above left, inner sep=2pt] at ($(10)+(1pt,-1pt)$) {$p_{10}$};
\end{tikzpicture}
\caption{The framework $G(p)$ of Example~\ref{ex:ten-numbers}, which has a
non-zero self-stress. The stress is negative on the four dashed edges and
positive on the other edges.}
\label{fig:ten-stressed}
\end{figure}
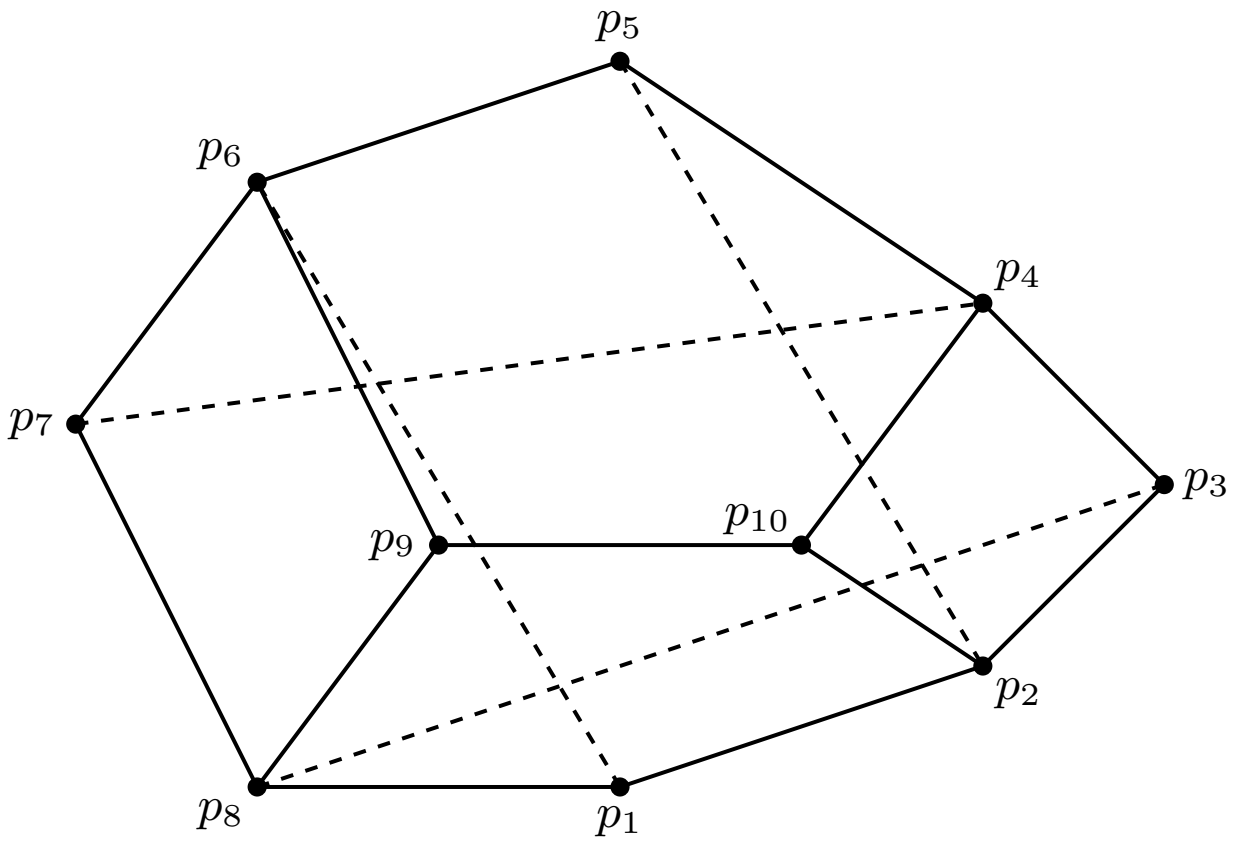

\begin{example}\label{ex:ten-numbers}
Consider the framework $G(p)$ with
\[
\begin{array}{lllll}
  p_1=(8,1), & p_2=(14,3), & p_3=(17,6), & p_4=(14,9), & p_5=(8,13),\\
  p_6=(2,11), & p_7=(-1,7), & p_8=(2,1), & p_9=(5,5), & p_{10}=(11,5),
\end{array}
\]
see Figure~\ref{fig:ten-stressed}. For the first cycle we have
\[
  M_1=\frac{[\,10\;2\;5\,]\,[\,2\;3\;8\,]\,[\,3\;4\;7\,]\,[\,4\;10\;9\,]}
           {[\,10\;2\;9\,]\,[\,2\;3\;5\,]\,[\,3\;4\;8\,]\,[\,4\;10\;7\,]}
     =\frac{18\cdot 30\cdot 51\cdot(-24)}{(-12)\cdot 48\cdot 60\cdot(-54)}
     =-\frac{17}{48},
\]
and in the same way
\[
  M_1=-\frac{17}{48},\qquad M_2=\frac{15}{4},\qquad M_3=\frac{7}{72},\qquad
  M_4=-\frac{9}{2},\qquad M_5=\frac{3}{5},\qquad M_6=\frac{3}{4}.
\]
Then $1-M_1M_2M_3M_4=\frac{429}{1024}$, and~\eqref{eq:ten-solution} gives
\[
  x_{2,10}=16,\qquad x_{4,10}=\frac{20}{3},\qquad x_{6,9}=-24,\qquad
  x_{8,9}=\frac{10}{3}.
\]
Both sides of~\eqref{eq:ten-last} are equal to $3$, so $F(p)=0$ and
$x_{2,5}=4$. One checks directly that every vertex of $G(p)$ has
non-hypercollinear edges, and that the lines $p_4p_7$, $p_6p_1$ and $p_8p_3$
are neither concurrent nor parallel. By Corollary~\ref{cor:ten}, the
framework $G(p)$ has a self-stress which is non-zero on all edges and
unique up to a scalar factor. Indeed, the stress
\[
\begin{array}{llllll}
  s_{1,2}=75, & s_{2,3}=120, & s_{3,4}=60, & s_{4,5}=50, & s_{5,6}=25, & s_{6,7}=32,\\
  s_{7,8}=18, & s_{8,1}=90, & s_{1,6}=-15, & s_{3,8}=-36, & s_{5,2}=-25, & s_{7,4}=-10,\\
  s_{10,2}=20, & s_{10,4}=10, & s_{10,9}=15, & s_{9,6}=12, & s_{9,8}=18
\end{array}
\]
is a self-stress of $G(p)$. For instance, at $p_{10}$ we have
$20\,(3,-2)+10\,(3,4)+15\,(-6,0)=(0,0)$. Its phantom variables are the
numbers found above: at $p_2$ equation~\eqref{eq:ten-x} reads
\[
  120\,(3,3)+16\cdot 20\,(-3,2)+4\cdot(-25)\,(-6,10)=(0,0),
\]
so that $x_{2,10}=16$ and $x_{2,5}=4$.
\end{example}

\begin{remark}\label{rem:ten-cross-ratio}
Dividing the last equation of~\eqref{eq:ten-system} by the previous one we
get
\[
  \frac{x_{2,5}}{1-x_{2,5}}:\frac{x_{2,10}}{1-x_{2,10}}
  =\frac{M_6}{M_5}
  =\frac{[\,5\;2\;1\,]\,[\,2\;10\;3\,]}{[\,5\;2\;3\,]\,[\,2\;10\;1\,]} .
\]
The right-hand side is a cross-ratio of the four lines $p_2p_5$,
$p_2p_{10}$, $p_2p_1$, $p_2p_3$ through $p_2$. So the two phantom variables
at $p_2$ determine each other, and the relation between them depends only
on the directions of the edges at $p_2$. This relation is
equation~\eqref{eq:system} for the cycle $p_{2,L}$, $\hat p_{2,10}$,
$p_{2,R}$, $\hat p_{2,5}$, which turns at both added vertices: by
Corollary~\ref{cor:turning} its combinatorial coefficient is
$\frac{1-x_{2,10}}{x_{2,10}}\cdot\frac{x_{2,5}}{1-x_{2,5}}$, and the Ceva
coefficient of its reduced cycle is
$\frac{[\,2\;10\;1\,]}{[\,2\;10\;3\,]}\cdot\frac{[\,2\;5\;3\,]}{[\,2\;5\;1\,]}$.
This cycle is the difference of $C_6$ and $C_5$ in the cycle space.
\end{remark}

\begin{remark}\label{rem:ten-other-variables}
The variables $x_{6,1}$, $x_{4,7}$ and $x_{8,3}$ do not enter the
system~\eqref{eq:ten-system}. They are found from three more cycles, each
of which passes through one of the vertices $\hat p_{6,1}$,
$\hat p_{4,7}$, $\hat p_{8,3}$. For instance, one can take the cycles
$C_7=\tau(C_5)$, $C_8$ and $C_9=\tau(C_8)$ with the following reduced
cycles:
\[
\renewcommand{\arraystretch}{1.3}
\begin{array}{c|l|l|l}
   & \text{vertices of } C_k' & \text{frame points of } C_k' & 1/X(C_k)\\ \hline
  C_7 & p_1,\ p_6,\ p_9,\ p_8 & p_2,\ p_7,\ p_{10},\ p_3
      & x_{6,9}\,/\,(x_{6,1}\,x_{8,9})\\
  C_8 & p_7,\ p_4,\ p_3,\ p_2,\ p_{10},\ p_9,\ p_8
      & p_6,\ p_{10},\ p_8,\ p_5,\ p_4,\ p_6,\ p_3
      & x_{2,10}\,/\,\bigl((1-x_{4,7})(1-x_{8,9})\bigr)\\
  C_9 & p_3,\ p_8,\ p_7,\ p_6,\ p_9,\ p_{10},\ p_4
      & p_2,\ p_9,\ p_4,\ p_1,\ p_8,\ p_2,\ p_7
      & x_{6,9}\,/\,\bigl((1-x_{8,3})(1-x_{4,10})\bigr)
\end{array}
\]
Here $C_7$ passes through $p_{6,L}$ and $p_{8,L}$, the cycle $C_8$ through
$p_{4,R}$, $p_{2,L}$ and $p_{8,R}$, and $C_9$ through $p_{8,R}$, $p_{6,L}$
and $p_{4,R}$. In Example~\ref{ex:ten-numbers} we get $M(C_7')=\frac{27}{40}$,
$M(C_8')=\frac{144}{49}$, $M(C_9')=-\frac{216}{17}$ and
\[
  x_{6,1}=-\frac{32}{3},\qquad x_{4,7}=\frac{10}{3},\qquad
  x_{8,3}=\frac{4}{3}.
\]
These three equations do not give new conditions on the framework: in the
proof of Proposition~\ref{prop:ten}(ii) the equilibrium at the vertices
$\hat p_{6,1}$, $\hat p_{4,7}$, $\hat p_{8,3}$ follows from the equilibrium
at the other vertices.
\end{remark}

\begin{remark}\label{rem:ten-lines}
The assumption on the lines $p_4p_7$, $p_6p_1$, $p_8p_3$ in
Proposition~\ref{prop:ten}(ii) cannot be omitted. If these three lines pass
through one point $O$, then the moments of the forces $g_1$, $g_2$, $g_3$
with respect to $O$ vanish for every stress, and the equilibrium conditions
at the other $19$ vertices of the phantom no longer imply that
$g_1=g_2=g_3=0$. Exact computations confirm that the statement fails: at
each of $60$ random rational configurations with three concurrent lines
that we tested we have $F(p)=0$, while $59$ of these frameworks have no
non-zero self-stress.

In fact, exact computations at $149$ random rational configurations give the
identity
\[
  (y_2-y_1)\,F(p)=\pm\,\det R_0(p)\cdot\Lambda(p)\cdot B(p) ,
\]
which we do not prove here; the sign depends on the order of the rows of
$R_0(p)$. All computations mentioned in this paper were done in exact
rational arithmetic; the scripts are provided as supplementary material.
Here $y_i$ is the second coordinate of $p_i$, and $R_0(p)$ is the
$17\times 17$ matrix obtained from the rigidity matrix of $G(p)$ by
deleting the two columns of $p_1$ and the first column of $p_2$; for
$y_1\neq y_2$ the framework $G(p)$ has a non-zero self-stress if and only
if $\det R_0(p)=0$ (cf.~\cite{WhiteWhiteley1983}). The second factor
\[
  \Lambda(p)=[\,4\;7\;6\,]\,[\,1\;8\;3\,]-[\,4\;7\;1\,]\,[\,6\;8\;3\,]
\]
vanishes if and only if the lines $p_4p_7$, $p_6p_1$, $p_8p_3$ are
concurrent or parallel, and
\[
  B(p)=\frac{[\,1\;2\;5\,]\,[\,2\;9\;10\,]\,[\,4\;5\;6\,]\,[\,4\;7\;10\,]}
  {[\,1\;2\;6\,]\,[\,1\;2\;10\,]\,[\,1\;3\;8\,]\,[\,1\;6\;7\,]\,[\,2\;3\;10\,]\,
   [\,2\;5\;6\,]^2\,[\,3\;4\;8\,]\,[\,4\;5\;7\,]^2\,[\,4\;7\;8\,]\,
   [\,4\;9\;10\,]^2\,[\,6\;8\;9\,]}
\]
is a ratio of products of brackets, which are non-zero by our assumption.
Note that none of the factors $\det R_0(p)$, $\Lambda(p)$, $B(p)$ is
projectively invariant (Remark~\ref{rem:bracket-not-invariant}), while
$F(p)$ is.
\end{remark}

\begin{remark}\label{rem:ten-partial}
Proposition~\ref{prop:ten} and Corollary~\ref{cor:ten} concern the
self-stresses that are non-zero on all edges. Let us describe the other
non-zero self-stresses of a framework $G(p)$ in which every vertex has
non-hypercollinear edges. At every vertex the number of edges with a non-zero
stress is different from $1$ and $2$, since two non-zero forces in
equilibrium act along one line. A direct enumeration shows that the set of
edges with a non-zero stress is then the set of all edges, or the set of
edges of $G-v_i$ for some $i\in\{1,3,5,7\}$, or the set of edges of
$G-\{v_9,v_{10}\}$.

The last case is of special interest. The graph $G-\{v_9,v_{10}\}$ is the
graph of the cube, and its frameworks with a non-zero self-stress are the
projections of polyhedral surfaces with the combinatorics of the
cube~\cite{Whiteley1982,CrapoWhiteley1993}. For such a framework, the octagon
$p_1p_2\ldots p_8$ with the frame edges $p_1p_6$, $p_3p_8$, $p_5p_2$,
$p_7p_4$ is a framed cycle with a non-zero stress, so its Ceva coefficient
is equal to $1$ by Proposition~\ref{prop:ceva-stress}. On the other hand,
cancelling the common brackets in~\eqref{eq:ten-M} we get
\[
  M_1M_2M_3M_4=
  \frac{[\,1\;2\;5\,]\,[\,2\;3\;8\,]\,[\,3\;4\;7\,]\,[\,4\;5\;2\,]\,
        [\,5\;6\;1\,]\,[\,6\;7\;4\,]\,[\,7\;8\;3\,]\,[\,8\;1\;6\,]}
       {[\,1\;2\;6\,]\,[\,2\;3\;5\,]\,[\,3\;4\;8\,]\,[\,4\;5\;7\,]\,
        [\,5\;6\;2\,]\,[\,6\;7\;1\,]\,[\,7\;8\;4\,]\,[\,8\;1\;3\,]},
\]
which is exactly the Ceva coefficient of this framed octagon. In particular,
the product $M_1M_2M_3M_4$ does not depend on $p_9$ and $p_{10}$. Hence
$M_1M_2M_3M_4=1$ whenever $G(p)$ has a self-stress that vanishes exactly on
the five edges at $p_9$ and $p_{10}$, wherever these two points are. These
frameworks satisfy the pure condition of $G$, but they are excluded in
Corollary~\ref{cor:ten}: the linear system~\eqref{eq:ten-linear} is
degenerate for them. In our exact computations $F(p)=0$ at all such
frameworks, in agreement with the identity of Remark~\ref{rem:ten-lines}.
\end{remark}

\section{Further work}\label{sec:further}

The system of Theorem~\ref{thm:system} depends on two choices: the choice of
the phantom, that is, of the tuples $C(p_i)$ and of the splittings
$N(p_i)=L(p_i)\cup R(p_i)\cup C(p_i)$ at each step, and the choice of the
cycles. In Sections~\ref{sec:eight} and~\ref{sec:ten} we made these choices
by hand.
\vspace{2mm}

\begin{problem}\label{prob:optimise}
How should one choose the phantom and the cycles in order to solve the system~\eqref{eq:system} in the simplest way?
\end{problem}

Let us collect what we know about this problem.

\medskip\noindent\emph{The number of variables is fixed.}
An elementary phantomisation replaces a vertex of degree $d$ by two vertices
whose degrees sum up to $d+n$. So a vertex of degree $d\ge n+1$ is split
$d-n-1$ times before all its copies have degree $n+1$, and every phantom of
$G(p)$ has
\[
  n\sum_{i}\,(\deg p_i-n-1)
\]
phantom variables, where the sum is taken over the vertices of degree at
least $n+2$. This number is four for $G_8$ and eight for the graph $G$ of
Section~\ref{sec:ten}. What does depend on the choices is the number of
variables that have to be found: one of four in the first example, and five
of eight in the second one.

\medskip\noindent\emph{The choice of the cycles.}
By Corollaries~\ref{cor:phantom-factors} and~\ref{cor:turning}, an added
vertex on a cycle $C$ contributes one factor to $X(C)$. So the equation of a
cycle is simple if the cycle passes through few added vertices. In both
examples every cycle we use meets at most three of them, and the system is
solved in two steps.
\vspace{2mm}

In Section~\ref{sec:eight} the two cycles differ only in
the copy of $p_1$ through which they pass; their equations have the form
$1/x=M_1$ and $1/(1-x)=M_2$, and the variable is eliminated by adding the
inverses. In Section~\ref{sec:ten} the cycles $C_1,\ldots,C_4$ give the
linear system~\eqref{eq:ten-linear}, in which consecutive equations share one
variable, and the pair $C_5$, $C_6$ is treated as in the first example.
\vspace{2mm}

It
would be interesting to know for which graphs there is a phantom with a
family of cycles of these two types that determines all the variables needed, and
whether such a family can be found by a combinatorial algorithm. Note that a
cycle of $G$ through a vertex of high degree may lift to several cycles of
the phantom, which pass through different copies of this vertex or through
different added vertices; so the cycles of the phantom are not determined by
those of $G$.

\medskip\noindent\emph{Eliminating the variables.}
In each equation of~\eqref{eq:system} the left-hand side $1/X(C)$ is a
rational function of the variables that depends only on the graph, on the
phantom and on the cycle, while the right-hand side $M(C')$ depends only on
$G(p)$. So for a fixed phantom and fixed cycles $C_1,\ldots,C_k$ the system
says that the point $\bigl(M(C'_1),\ldots,M(C'_k)\bigr)$ lies in the image of
the rational map
\[
  \Xi\colon(x_v)_v\longmapsto\bigl(1/X(C_1),\ldots,1/X(C_k)\bigr),
  \qquad x_v\neq 0,1 ,
\]
which is determined by the combinatorics alone. The image of $\Xi$ is a
constructible set, so its Zariski closure is cut out by polynomials in $k$
variables that again depend only on the combinatorics. Eliminating all the
variables therefore leads to conditions of the form
\[
  \Phi\bigl(M(C'_1),\ldots,M(C'_k)\bigr)=0 ,
\]
which are rational in the brackets of $G(p)$, as
in~\eqref{eq:eight-condition} and~\eqref{eq:ten-F}. One obtains a single such
condition when $\Xi$ is generically finite onto its image and the number of
cycles exceeds by one the number of variables that have to be found: there
are two cycles and one variable in Section~\ref{sec:eight}, and six cycles
and five variables in Section~\ref{sec:ten}. Since $\Phi=0$ describes the
closure of the image, it is a necessary condition, and it is sufficient
outside a proper closed subset.
\vspace{2mm}

The shape of $\Phi$ is governed by the two edges at each added vertex. Taking
the logarithms of the absolute values makes the system linear in the numbers
$\log|x_v|$ and $\log|1-x_v|$, but these are bound by the single relation
$x_v+(1-x_v)=1$, and it is this relation that makes $\Phi$ additive rather
than a monomial in the $M(C')$: in Section~\ref{sec:eight} the two equations
$1/x=M_1$ and $1/(1-x)=M_2$ are combined into $1/M_1+1/M_2=1$.

\medskip\noindent\emph{The equations that are left out.}
We use only some of the equations of a basis of the cycle space
(Remark~\ref{rem:few-equations}). The price is a set of degenerate
configurations in which the remaining equations do not follow: in
Section~\ref{sec:ten} these are the frameworks in which the lines $p_4p_7$, $p_6p_1$, $p_8p_3$
are concurrent or parallel,
and they produce the additional factor $\Lambda(p)$ of
Remark~\ref{rem:ten-lines}, while in Section~\ref{sec:eight} no additional
factor occurs (Remark~\ref{rem:eight-pure}).
\vspace{2mm}

A good choice of the phantom and
of the cycles should keep this set small and describe it explicitly. In
particular, we do not know whether for every generically isostatic graph
the choices can be made so that the resulting condition coincides with the
pure condition up to a product of brackets, as it does for $G_8$.

\section*{Acknowledgements} The first author of this paper is supported by a grant from XTX Markets. The second author 
was supported by the Leverhulme Trust through the Research Project Grant ``Extending Rigidity and Graphic Statics'' (RPG-2025-315), and by UK Research and Innovation (grant number UKRI2397) through the EPSRC Mathematical Sciences Small Grant scheme.

\section*{AI Disclosure} All mathematical ideas and results in this paper are the authors' own. Claude (Fable 5.2) was used to assist in drafting and checking proofs, in verifying the examples by computer, and in improving the
presentation of the manuscript. The authors independently verified all mathematical arguments and take full responsibility for the content of the paper.

\bibliographystyle{abbrv}
\bibliography{references-edgeq}

\end{document}